\documentclass[reqno]{amsart}
\usepackage[T1]{fontenc}
\usepackage{lmodern}
\usepackage{amsmath}
\usepackage{amssymb}
\usepackage{hyperref}
\hypersetup{ colorlinks = true, urlcolor = blue, linkcolor = blue, citecolor = red }
\usepackage[margin=1in]{geometry}
\usepackage{xcolor}
\usepackage{enumitem}
\DeclareMathOperator{\tr}{tr}
\DeclareMathOperator{\osc}{osc}
\DeclareMathOperator{\loc}{loc}
\newcommand{\R}{\mathbb{R}}
\newcommand{\ov}{\overline}
\newcommand{\norm}[1]{\left\lVert#1\right\rVert}
\newcommand{\M}{\mathcal{M}_{\lambda,\Lambda}}
\theoremstyle{plain}
\newtheorem{thm}{Theorem}[section]
\newtheorem{lem}{Lemma}[section]
\newtheorem{prop}{Proposition}[section]
\newtheorem{cor}{Corollary}[section]
\theoremstyle{definition}
\newtheorem{defn}{Definition}[section]
\theoremstyle{remark}
\newtheorem{rmk}{Remark}[section]
\numberwithin{equation}{section}

\DeclareMathOperator{\Lip}{Lip}
\newcommand{\eps}{\varepsilon}
\hypersetup{
 pdftitle={Time derivative estimates for degenerate and singular  parabolic equations},
 pdfauthor={Hongsoo Kim and Seunghyun Kim}}

\title[Time derivative estimates for parabolic equations]
{Time derivative estimates for degenerate and singular parabolic equations}

\author[H. Kim]{Hongsoo Kim}
\address{Department of Mathematical Sciences, Seoul National University, Seoul 08826, Republic of Korea}
\email{rlaghdtn98@snu.ac.kr}

\author[S. Kim]{Seunghyun Kim}
\address{Applied Mathematics and Computational Sciences (AMCS), Computer, Electrical and Mathematical Sciences and Engineering Division (CEMSE), King Abdullah University of Science and Technology (KAUST), Thuwal, 23955-6900, Kingdom of Saudi Arabia}
\email{seung.kim@kaust.edu.sa}


\begin{document}
\everymath{\displaystyle}

\begin{abstract}
We establish interior $L^\infty$ estimates for the time derivatives of
viscosity solutions to the fully nonlinear parabolic equation
\[
 u_t=|Du|^\gamma F(D^2u),\qquad \gamma>-1,
\]
and of weak solutions to the parabolic $p$-Laplace equation
\[
 u_t=\operatorname{div}(|Du|^{p-2}Du),\qquad 1<p<\infty.
\]
Here $F$ is uniformly elliptic with $F(0)=0$, and no convexity or concavity assumption on $F$ is required.
Our approach relies on a direct analysis of time increments in both the nondivergence and divergence settings. 

For the fully nonlinear equation, we compare time increments directly in the viscosity sense, without using smooth approximations.
A quadratic term in the matrix inequality arising from the doubling of variables controls the error due to the different gradients at the two contact points.
In the singular case, we locate a region where the equation is uniformly parabolic and combine a H\"older estimate for time increments with a radial barrier argument.
For the parabolic $p$-Laplace equation, we exploit the divergence structure to control time increments through energy estimates.
As a consequence, for the fully nonlinear equation, we obtain gradient H\"older estimates with exponents determined by $\gamma$ and the regularity of solutions to the homogeneous elliptic equation.
In particular, we establish spatial $C^{1,\alpha}$ estimates for every $\alpha<\alpha_F$ satisfying $\alpha\leq1/(1+\gamma)$, where $\alpha_F$ denotes the optimal gradient H\"older exponent for solutions of $F(D^2u)=0$.
For equations with bounded continuous right-hand sides, we obtain the corresponding gradient H\"older estimates with the endpoint $\alpha=1/(1+\gamma)$ excluded.
We construct examples showing that Lipschitz continuity in time may fail for every $\gamma>-1$ and that endpoint gradient estimates may fail for $\gamma>0$.
\end{abstract}
\maketitle

\section{Introduction}\label{sec1}
In this paper, we study interior $L^\infty$ estimates for the time derivatives of solutions to degenerate and singular parabolic equations.
In the nondivergence setting, we study viscosity solutions to
\begin{equation}\label{eq}
 u_t=|Du|^\gamma F(D^2u)
 \qquad\text{in }Q_1,
\end{equation}
where $\gamma>-1$ and $F$ is uniformly elliptic with $F(0)=0$ as in \ref{ell}.
In the divergence setting, we study weak solutions to the parabolic $p$-Laplace equation
\begin{equation}\label{p lap}
 u_t=\operatorname{div}(|Du|^{p-2}Du)
 \qquad\text{in }Q_1,
\end{equation}
where $1<p<\infty$.
Here, $Q_1=B_1\times(-1,0]$.
Both equations exhibit degeneracy or singularity as $|Du|\to0$, depending on the values of $\gamma$ and $p$.
As an application of the time derivative estimates, we derive $C^{1,\alpha}$ estimates.

In both settings, an interior $L^\infty$ estimate for $u_t$ provides a way to transfer elliptic gradient estimates to the parabolic problem.
For the elliptic counterpart of \eqref{eq}, Imbert and Silvestre \cite{IS13} proved interior $C^{1,\alpha}$ estimates for viscosity solutions of
\[
 |Dv|^\gamma F(D^2v)=f\qquad\text{in }B_1,
\]
where $\gamma>0$ and $f\in C(B_1)\cap L^\infty(B_1)$.
A key ingredient in their proof is the cutting lemma \cite[Lemma~6]{IS13}, which reduces the homogeneous equation $|Dv|^\gamma F(D^2v)=0$ to $F(D^2v)=0$.
For \eqref{eq}, however, the right-hand side on a fixed time slice is formally $u_t$, even in the absence of an external forcing term.

Interior H\"older estimates for $Du$ have been obtained in both settings without first establishing a bound for $u_t$.
For \eqref{eq} with $\gamma=0$, such estimates follow from the classical theory of uniformly parabolic equations \cite{W92}.
For every $\gamma>-1$, Lee, Lee and Yun \cite{LLY2024} proved interior $C^{1,\alpha}$ estimates under the assumptions of convexity and $C^{1,\kappa}$ regularity of $F$.
More recently, Wang \cite{Wang26} obtained an estimate without convexity or concavity for any prescribed $\alpha\in(0,1)$, provided that $|\gamma|+(\Lambda/\lambda-1)$ is sufficiently small in terms of $n$ and $\alpha$.

For the parabolic $p$-Laplace equation \eqref{p lap}, interior H\"older estimates for the spatial gradient of bounded weak solutions go back to DiBenedetto and Friedman \cite{DF85} and Wiegner \cite{Wie86}.
A viscosity approach to the same problem emerged from the study of the more general family
\[
 u_t=|Du|^\gamma\Delta_p^N u,
 \qquad 1<p<\infty,\quad \gamma>-1,
\]
where $\Delta_p^N$ denotes the normalized $p$-Laplacian.
The choice $\gamma=p-2$ recovers \eqref{p lap}.
Jin and Silvestre \cite{JS17} proved interior H\"older estimates for $Du$ in the normalized case.
Imbert, Jin and Silvestre \cite{IJS19} extended these estimates to all $\gamma>-1$, thus giving a viscosity proof of gradient H\"older regularity for \eqref{p lap} in both the degenerate and singular ranges.

We next turn to the time derivative of weak solutions to \eqref{p lap}.
For $p\geq2$, Lindqvist \cite{Lin08} proved that $u_t\in L^{p/(p-1)}_{\mathrm{loc}}$.
In the singular range $1<p<2$, he showed that bounded weak solutions satisfy $u_t\in L^q_{\mathrm{loc}}$ for some $q>1$ \cite{Lin17}.
Dong, Peng, Zhang and Zhou \cite{DPZZ20} proved that $u_t\in L^2_{\loc}$ for $1<p<3$, and Feng, Parviainen and Sarsa \cite[Corollary~2.5]{FPS22} extended this result to the full range $1<p<\infty$.

For \eqref{p lap} with $p>2$, Lee, Lian, Yun and Zhang \cite{LLYZ25} used Bernstein's method to prove an interior $L^\infty$ estimate for $u_t$.
This allowed them to reduce the problem of optimal spatial gradient regularity to the corresponding elliptic $p$-Poisson problem.
They also proved the time derivative estimate for the more general equation $u_t=|Du|^\gamma\Delta_p^N u$ when $\gamma>0$.
Lee and Yun \cite{LY26} treated the normalized case $\gamma=0$.
However, these results do not cover the singular parabolic $p$-Laplace equation \eqref{p lap} with $1<p<2$, which corresponds to $\gamma=p-2<0$.

For the fully nonlinear equation \eqref{eq} with $\gamma>0$, Lee, Lian, Yun and Zhang \cite[Theorems~1.3 and~4.2]{LLYZ25} proved an interior $L^\infty$ estimate for $u_t$ assuming only uniform ellipticity and convexity or concavity of $F$.
This removed the smoothness assumption on $F$ in the degenerate case.
Applying elliptic regularity theory on time slices, they obtained the optimal spatial H\"older exponent $1/(1+\gamma)$ for $Du$.
Their construction of smooth approximations relies on convexity or concavity.
Moreover, their Bernstein argument requires an auxiliary exponent $\beta\in[0,1)$ satisfying $\gamma+\beta\geq1$ \cite[Lemma~4.1]{LLYZ25}, a condition that cannot hold for $-1<\gamma<0$.

It is therefore natural to ask whether an interior $L^\infty$ estimate for $u_t$ holds for \eqref{eq} under uniform ellipticity alone and for \eqref{p lap} in the singular range $1<p<2$.

To see the difficulty in the nondivergence setting, fix a point $x$ and two times $s<t$ at which the spatial gradients are nonzero.
Omitting the dependence on $x$, we formally obtain from \eqref{eq}
\[
\begin{aligned}
u_t(t)-u_t(s)
=|Du(t)|^\gamma\big(F(D^2u(t))-F(D^2u(s))\big) +\big(|Du(t)|^\gamma-|Du(s)|^\gamma\big)F(D^2u(s)).
\end{aligned}
\]
Uniform ellipticity bounds the difference $F(D^2u(t))-F(D^2u(s))$ from above and below by the Pucci extremal operators applied to $D^2(u(t)-u(s))$.
When $\gamma\ne0$, however, the second term involves $F(D^2u(s))$ itself, for which we have no a priori bound.

A different difficulty arises in the divergence setting.
For the parabolic $p$-Laplace equation \eqref{p lap}, a natural approach is to differentiate the equation in time and apply an iteration argument to $w=u_t$.
Formally, testing the differentiated equation with $\eta^2w$, where $\eta$ is a cutoff function compactly supported in $B_1\times(-1,0)$, gives
\[
\begin{aligned}
\iint\eta^2|Du|^{p-2}|Dw|^2\,dx\,dt\leq C\iint
\big(\eta|\eta_t|+|Du|^{p-2}|D\eta|^2\big)|w|^2\,dx\,dt.
\end{aligned}
\]
For $p>2$, the weight $|Du|^{p-2}$ may vanish at critical points, so the left-hand side does not control the unweighted $L^2$ norm of $\eta Dw$.
For $1<p<2$, the same weight may become unbounded on the right-hand side, and even a local bound for $Du$ does not suffice to control the cutoff term.

In both settings, we overcome these difficulties by estimating time difference quotients over short intervals in terms of those over longer intervals (see also \cite{CK15}).
We use the doubling of variables method for \eqref{eq} and an energy argument for \eqref{p lap}.

We now state our main results.
Our first theorem establishes an interior Lipschitz estimate in time for the fully nonlinear equation \eqref{eq}.

\begin{thm}\label{thm1}
Let $\gamma>-1$ and let $u\in C(Q_1)\cap L^\infty(Q_1)$ be a viscosity solution to \eqref{eq}.
Then there exists a constant $C>0$ depending only on $n,\lambda,\Lambda,\gamma$ and $\norm{u}_{L^\infty(Q_1)}$ such that
\begin{equation}\label{goal}
 |u(x,t)-u(x,s)|\leq C|t-s|
 \qquad\text{for all } (x,t),(x,s)\in Q_{1/2}.
\end{equation}
In particular, $u$ is weakly differentiable in time and
\[
 \norm{u_t}_{L^\infty(Q_{1/2})}\leq C.
\]
\end{thm}

Our second main result provides an interior bound for the time derivative of weak solutions to the parabolic $p$-Laplace equation \eqref{p lap}.
\begin{thm}\label{thm:ptime}
Let $1<p<\infty$ and let $u\in C(Q_1)\cap L^\infty(Q_1)$ be a weak solution to \eqref{p lap}.
Then there exists a constant $C>0$ depending only on $n,p$ and $\norm{u}_{L^\infty(Q_1)}$ such that
\[
 |u(x,t)-u(x,s)|\leq C|t-s|\qquad\text{for all }(x,t),(x,s)\in Q_{1/2}.
\]
In particular, $u$ is weakly differentiable in time and $$\norm{u_t}_{L^\infty(Q_{1/2})}\leq C.$$
\end{thm}

\begin{rmk}\label{rmk:ptime}
By the equivalence of continuous weak and viscosity solutions
\cite[Definition~4.3 and Corollary~4.5]{JLM01},
Theorem~\ref{thm:ptime} also holds for bounded continuous viscosity solutions
of the parabolic $p$-Laplace equation.
\end{rmk}

We present the remaining regularity results in the fully nonlinear setting \eqref{eq}. 
The underlying strategy can also be adapted to the parabolic $p$-Laplace equation \eqref{p lap}.

For \eqref{eq}, Theorem~\ref{thm1} yields elliptic viscosity inequalities with bounded right-hand sides on each time slice.
Applying the elliptic gradient estimates of Ara\'ujo, Ricarte and Teixeira \cite{ART15} and interpolating in time, we obtain the following estimates for $Du$.

\begin{thm}\label{gradthm}
Let $\gamma>-1$ and let $u\in C(Q_1)\cap L^\infty(Q_1)$ be a viscosity solution to \eqref{eq}.
For every
\begin{equation}\label{allowed}
 \alpha\in(0,\alpha_F)\cap\left(0,\frac{1}{1+\gamma}\right],
\end{equation}
we have $u(\cdot,t)\in C^{1,\alpha}(B_{1/2})$ for all $t\in[-1/4,0]$, with the estimates
\begin{equation}\label{gradbound}
 \begin{aligned}
  \norm{Du}_{L^\infty(Q_{1/2})}&\leq C,\\
  |Du(x,t)-Du(y,s)|&\leq C\left(|x-y|^\alpha+|t-s|^{\frac{\alpha}{1+\alpha}}\right)
 \end{aligned}
\end{equation}
for all $(x,t),(y,s)\in Q_{1/2}$, where $C>0$ depends only on $n,\lambda,\Lambda,\gamma,\alpha$ and $\norm{u}_{L^\infty(Q_1)}$.
\end{thm}

\begin{rmk}\label{alpha_F}
The constant $\alpha_F=\alpha_F(n,\lambda,\Lambda)$ in Theorem~\ref{gradthm} denotes the optimal exponent in the interior $C^{1,\beta}$ regularity theory for $F$-harmonic functions, i.e., viscosity solutions of $F(D^2h)=0$ (see \cite[Chapter~5]{CC95} and \cite[Section~2]{ART15}).
\end{rmk}

\begin{rmk}\label{endpoint}
Since every $F$-harmonic function is a stationary solution of \eqref{eq}, a uniform spatial $C^\alpha$ estimate for $Du$ requires $\alpha\leq\alpha_F$.
For $\gamma>0$, the restriction $\alpha\leq1/(1+\gamma)$ is sharp even for the Laplacian (see \cite[Section~1.4]{LLYZ25}).
If $\gamma>0$ and $1/(1+\gamma)<\alpha_F$, then \eqref{gradbound} holds with the spatial and temporal exponents $1/(1+\gamma)$ and $1/(2+\gamma)$, respectively, as in \cite[Theorem~1.3]{LLYZ25}.
\end{rmk}

We also consider the inhomogeneous equation
\begin{equation}\label{forced}
 u_t=|Du|^\gamma F(D^2u)+f\qquad\text{in } Q_1,
\end{equation}
where $f\in C(Q_1)\cap L^\infty(Q_1)$.
The gradient estimates in \cite{LLY2024,Wang26} also apply to \eqref{forced} under the respective assumptions on $F$ and $\gamma$ stated above.
For analogous results on the normalized $p$-Laplacian with a source term, we refer to \cite{A20,AP18,AR20}.

Our estimates for \eqref{forced} are as follows.

\begin{thm}\label{forcedthm}
Let $\gamma>-1$, $f\in C(Q_1)\cap L^\infty(Q_1)$ and let $u\in C(Q_1)\cap L^\infty(Q_1)$ be a viscosity solution to \eqref{forced}.
For every
\[
 \alpha\in(0,\alpha_F)\cap\left(0,\frac{1}{1+\gamma}\right),
\]
we have
\begin{align*}
 \norm{Du}_{L^\infty(Q_{1/2})}&\leq C,\\
 |Du(x,t)-Du(y,s)|&\leq C\left(|x-y|^\alpha+|t-s|^{\frac{\alpha}{2-\alpha\gamma}}\right),\\
 |u(x,t)-u(x,s)|&\leq C|t-s|^{\frac{1+\alpha}{2-\alpha\gamma}}
\end{align*}
for all $(x,t),(y,s)\in Q_{1/2}$, where $C>0$ depends only on $n,\lambda,\Lambda,\gamma,\alpha$, $\norm{u}_{L^\infty(Q_1)}$ and $\norm{f}_{L^\infty(Q_1)}$.
\end{thm}

For the inhomogeneous equation \eqref{forced} with $\gamma\geq0$, we obtain H\"older continuity in time for every exponent less than one in the following cases.
As a consequence, we also recover the time exponent for $Du$ in Theorem~\ref{gradthm}.

\begin{cor}\label{strictrecovery}
Suppose $\gamma=0$, or $\gamma>0$ and $1/(1+\gamma)\leq\alpha_F$.
Under the hypotheses of Theorem~\ref{forcedthm}, $u$ is locally H\"older continuous in time for every exponent $0<\delta<1$.
Moreover, for every $\alpha$ as in Theorem~\ref{forcedthm},
\[
 |Du(x,t)-Du(x,s)|\leq C|t-s|^{\frac{\alpha}{1+\alpha}}
 \qquad\text{for all } (x,t),(x,s)\in Q_{1/2},
\]
where $C$ depends on the same quantities as in Theorem~\ref{forcedthm}.
\end{cor}

We note that unlike Theorem~\ref{gradthm}, Theorem~\ref{forcedthm} does not include the endpoint $\alpha=1/(1+\gamma)$.
This restriction is necessary in general.
While the $C^{1,1/(1+\gamma)}$ estimate holds for the elliptic equation $|Du|^\gamma\Delta u=f$ with $\gamma>0$ and bounded $f$ (see \cite{ART15}), the following examples show that it may fail for the corresponding parabolic equation even in one space dimension.
Moreover, Lipschitz continuity in time may fail for every $\gamma>-1$.

\begin{prop}\label{badsource}
Let $\gamma>-1$ and $F(X)=\tr X$.
There exist $f\in C(Q_1)\cap L^\infty(Q_1)$ and a bounded viscosity solution $u$ to \eqref{forced} such that $u$ is not locally Lipschitz in time and
\[
 \limsup_{x\to0}
 \frac{|Du(x,t_0)-Du(0,t_0)|}{|x|^{1/(1+\gamma)}}
 =+\infty
\]
for some $t_0\in(-1/4,0)$.
Moreover, if $\gamma>0$, we have
\[
 \limsup_{t\to t_0}
 \frac{|Du(0,t)-Du(0,t_0)|}{|t-t_0|^{1/(2+\gamma)}}
 =+\infty.
\]
\end{prop}

\begin{rmk} 
If $f$ depends only on time, the conclusions of
Theorems~\ref{thm1} and~\ref{gradthm} remain valid
for solutions of \eqref{forced}, with the constants
depending also on $\norm{f}_\infty$.
Indeed, the function
\[
 v(x,t)=u(x,t)-\int_0^t f(s)\,ds
\]
solves \eqref{eq} and satisfies $Dv=Du$.
\end{rmk}

\subsection{Outline of the proof}\label{outline}
The proofs of Theorems~\ref{thm1} and~\ref{thm:ptime} share a common strategy.
The main idea is to control time difference quotients over short intervals by those over longer intervals (see also \cite[Lemma~3.2 and Corollary~5.2]{CK15}).

More precisely, for $1/2\leq R\leq3/4$ and small enough $h>0$, set
\begin{equation*}
 K_R(h):=\max\left\{1,\
 \sup_{\substack{(x,t),(x,s)\in\ov Q_R\\t-s\geq h}}
 \frac{|u(x,t)-u(x,s)|}{t-s}\right\}.
\end{equation*}
Our aim is to bound $K_{1/2}(h)$ independently of $h$.
Writing $M=K_{R+d}(h)$ for  $0<d\leq3/4-R$, we have
$|u(x,t)-u(x,s)|\leq3Mh$ for $0<t-s<h$ in $\ov Q_{R+d}$.
This yields only $K_R(h/2)\leq6M$, which is too weak to obtain a uniform bound as $h\downarrow0$ by iteration.
To overcome this difficulty, we exploit the matrix inequality in the theorem of sums in the nondivergence setting and use an energy argument in the divergence setting.

\smallskip
\noindent\textit{Doubling the space and time variables.}
In the nondivergence setting, we adapt the doubling of variables method of Ishii and Lions \cite{IL90} and consider the auxiliary function
\[
 \Psi(x,t,y,s)
 =u(x,t)-u(y,s)-g(t-s)-Mh\chi(y,t)-J(x-y),
\]
where $\chi$ is a cutoff function, $J$ is a spatial penalty and $g'$ is comparable to $M$.
At an interior maximum, the lower test function has time derivative $g'(t-s)$, while the spatial gradients of the two test functions are $p=DJ(x-y)$ and $q=p-MhD\chi(y,t)$, respectively.

The presence of the cutoff function $\chi$ leads to an error involving $|p|^{-\gamma}-|q|^{-\gamma}$, which is the main difficulty in the comparison argument.
Let $X$ and $Y$ denote the spatial blocks of the matrices given by the theorem of sums.
The key observation is that the associated matrix inequality implies
\[
 F(Y)-F(X)\geq
 c\frac{(F(X)_+)^2}{\norm{D^2J(x-y)}}-C\frac{Mh}{d^2} \qquad\text{(Lemma~\ref{gain})}.
\]
By the viscosity inequality, $F(X)\geq cM|p|^{-\gamma}$.
For $\gamma>0$, we choose $J$ so that its Legendre transform $J^*(Du)$ involves the same power of $|Du|$ as the auxiliary function in the Bernstein argument of \cite{LLYZ25}.
With a suitable choice of $J$ for each $\gamma>-1$, the additional quadratic term absorbs the errors arising from localization.
We thus exclude an interior maximum of $\Psi$ without any smooth approximation of $u$ (Lemma~\ref{interior}).

By considering a constrained maximum of $\Psi$, we obtain a lower bound for the spatial oscillation near a point where the localized time increment is nearly maximal (Proposition~\ref{compare}).
For $\gamma\geq0$, this lower bound contradicts the spatial Lipschitz estimate when $M$ is sufficiently large in terms of $d$.
This leads to
\[
 K_R(h)\leq\max\{Cd^{-3},\tfrac34 K_{R+d}(h)\},
\]
and iteration in $R$ proves Theorem~\ref{thm1} for $\gamma\geq0$.

\smallskip
\noindent\textit{The singular case.}
For $-1<\gamma<0$, the preceding argument breaks down because the spatial penalty involves the factor $(Mh)^{(\gamma-1)/2}$ and $Mh$ may be arbitrarily small.
Nevertheless, the lower bound for the spatial oscillation remains useful.

To explain our strategy, for $0<\tau<h$, let $\delta_\tau u(x,t)=u(x,t)-u(x,t-\tau)$ denote the time increment of $u$.
We average consecutive increments of length $\tau$ until their total length reaches or exceeds $h$.
By the definition of $M$, the absolute value of this average is bounded by $M\tau$.
Comparing $\delta_\tau u(x,t)$ with this average, we obtain
\[
 |\delta_\tau u(x,t)|
 \leq M\tau+\osc_{[t-h,t]}\delta_\tau u(x,\cdot).
\]
Thus, it suffices to control the oscillation of the time increment over an interval of length $h$.

For this purpose, we establish a H\"older estimate for time increments in regions where the rescaled equation is uniformly parabolic (Lemma~\ref{relative}).
The key feature of this estimate is that the H\"older seminorm of a time increment is controlled by its own supremum norm.
If the estimate can be applied on an intrinsic time scale $T\gg h$, then, since $|\delta_\tau u|\leq3Mh$, we obtain
\[
 \osc_{[t-h,t]}\delta_\tau u(x,\cdot)
 \leq C\left(\frac hT\right)^{\theta_0}Mh.
\]
We are therefore led to find a region where the rescaled equation is uniformly parabolic and the intrinsic time scale is sufficiently large compared with $h$.

The key observation is that a large spatial slope increases the intrinsic time scale in the singular case.
Indeed, if $\Omega(r)$ denotes the spatial oscillation of $u$ on a ball of radius $r$ at a fixed time, the corresponding intrinsic time scale is
\[
 T=r^2\left(\frac{\Omega(r)}r\right)^{-\gamma}.
\]
A large ratio $\Omega(r)/r$ alone, however, does not guarantee that $T$ is sufficiently large, since $r$ may be very small.

Taking $g(\tau)=M\tau$ and $d=h^\nu$ for some sufficiently small $\nu>0$, we use the lower bound for the spatial oscillation near a point where the localized time increment is nearly maximal.
Combining this bound with the spatial Lipschitz estimate at larger scales and a doubling argument, we find a sufficiently small radius $r$ such that
\[
 \Omega(4r)\leq C\Omega(r)
 \qquad\text{and}\qquad
 T\geq chd^{-\eta}
\]
for some $\eta>0$.
After rescaling, the solution has unit spatial oscillation but small variation in time.
A compactness argument therefore gives a nonconstant Lipschitz limit independent of time.
Using Corollary~\ref{close}, we then find a ball where the test gradients of the rescaled solution are bounded above and away from zero, without assuming continuity of $Du$.
On this ball, we can apply Lemma~\ref{relative} and the averaging argument above.

The ball, however, need not contain the point where the localized time increment is nearly maximal.
To transfer the estimate to this point, we compare $u(x,t)-u(x,s)-M(t-s)$ with a radial barrier in an annulus.
Applying the resulting estimate to both $u$ and $-u$, we obtain
\begin{equation}\label{outline-step}
 K_R(h/2)\leq(1+Ch^{\nu\theta})K_{R+h^\nu}(h)
\end{equation}
for some $\theta>0$.
Since both $h^\nu$ and $h^{\nu\theta}$ are summable along dyadic scales, iteration gives the desired uniform bound for $K_{1/2}(h)$.

\smallskip
\noindent\textit{The parabolic $p$-Laplace equation.}
To prove Theorem~\ref{thm:ptime}, we exploit the divergence structure to derive $L^m$ estimates for the normalized excess
\[
 W(t,s):=(v(t)-v(s))_+
 =\frac{(u(t)-u(s)-M(t-s))_+}{Mh},
\]
where $v(t):=(u(t)-Mt)/(Mh)$ and we omit the spatial variable for simplicity.
We first derive a weighted energy estimate for the spatial gradient of $W$ by testing the difference of the equations at times $t$ and $s$ with $\eta^m W^{m-1}$, where $\eta$ is a suitable cutoff function.

The key step is to estimate the integral of $W^m$ in terms of the spatial energy.
To this end, we introduce an intermediate time $\tau\in(s,t)$.
Testing the difference of the equations at times $\tau$ and $s$ with $\eta^m W(\tau,s)^{m-1}$ would recover the power $W(t,s)^m$ by integration in $\tau$.
However, integration by parts in $s$ may produce a boundary term at $s=t-h$, since $W(\tau,t-h)$ need not vanish.
We therefore truncate $W(\tau,s)$ at $W(t,s)$ and
use $\eta^m Z^{m-1}$ with
\[
 Z:=\min\{W(t,s),W(\tau,s)\}.
\]
This choice preserves the identity
\[
 \int_s^t Z^{m-1}v_t(\tau)\,d\tau
 =\frac1m W(t,s)^m
\]
and ensures that $Z=0$ at both $s=\tau$ and $s=t-h$,
since $W(t,t-h)=0$ by the definition of $M$.
Using this identity, we recover the integral of
$(\eta W)^m$ from the term involving $v_t(\tau)$,
while integration by parts in $s$ reduces the term
involving $v_t(s)$ to a cutoff term.
The mixed spatial term arising from the truncation
is controlled by the weighted energy obtained from
the first test using Lemma~\ref{lem:pflux}.

Since $W(t,s)=0$ whenever $t-s\geq h$, the additional
integration in time yields a factor of $h$.
In the singular case $1<p<2$, this factor compensates
for the loss of $h^{p-2}$ in the energy estimate,
yielding a gain of $h^{p-1}$.
Combining the two estimates, we obtain a gain of
$h^{q-1}/d^2$ in estimating the integral of $(\eta W)^m$
in terms of that of $(\eta W)^{m-2}$,
where $q=\min\{p,2\}$.
Applying H\"older's inequality, we obtain
\[
 \norm{W}_{L^m}
 \leq C_{m}\frac{h^{(q-1)/2}}{d}
 \qquad\text{(Lemma~\ref{lem:pmoment})},
\]
where the norm is taken over all $(x,s,t)$ with
$(x,s),(x,t)\in Q_{R+d/2}$ and $0<t-s<h$.

To obtain a pointwise bound for $W$, we use
Chebyshev's inequality to bound the measure of its
superlevel sets in terms of the preceding $L^m$ estimate.
If the desired pointwise bound fails, the continuity
estimates for $u$ give a lower bound for the measure
of a suitable superlevel set.
Choosing $m$ sufficiently large, we obtain a
contradiction for small $h$.
This yields \eqref{outline-step} with $\theta=1$.
The same dyadic iteration then proves
Theorem~\ref{thm:ptime}.

\smallskip
\noindent\textit{Gradient estimates.}
By Theorem~\ref{thm1}, we may regard $u_t$ as a bounded right-hand side in the corresponding elliptic equation.
We therefore apply the elliptic gradient estimates in \cite{ART15} on each time slice and obtain Theorem~\ref{gradthm} by interpolation in time.

For the inhomogeneous equation \eqref{forced}, the Lipschitz estimate in time may fail.
We therefore compare $u$ at each step of the affine approximation with a solution of the homogeneous equation \eqref{eq} having the same parabolic boundary values.
For an affine approximation with slope $b$ at scale $r$, we choose the intrinsic time scale $T=r^2(|b|+r^\alpha)^{-\gamma}$.
This yields an approximation error of order $r^{1+\alpha}$ and hence the spatial $C^{1,\alpha}$ estimate.

For $-1<\gamma\leq0$, we also obtain the desired time estimate since $T\geq r^{2-\alpha\gamma}$.
For $\gamma>0$, however, $T$ may be much smaller than $r^{2-\alpha\gamma}$ when $|b|$ is large compared with $r^\alpha$.
The key observation is that at the first scale where $|b|>Kr^\alpha$ for some large $K$, $T$ is still comparable to $r^{2-\alpha\gamma}$ and the gradient of the rescaled solution is bounded away from zero.
In this nondegenerate regime,  Proposition~\ref{almostlip} gives H\"older continuity in time for every exponent less than one, which allows us to obtain the desired time estimate at all smaller scales.
Its proof relies on a bootstrap argument based on homogeneous approximation and Lemma~\ref{relative}.
We thus recover the desired time exponent $(1+\alpha)/(2-\alpha\gamma)$ for $u$ in the degenerate case, completing the proof of Theorem~\ref{forcedthm}.

\smallskip
\noindent\textit{Counterexamples.}
Starting from an explicit one-dimensional solution of \eqref{eq},
we construct a profile $U$ by replacing a constant with a slowly diverging function chosen so that $U_t-|U_x|^\gamma U_{xx}$ tends to zero at the origin.
The resulting profile $U$ fails to be Lipschitz in time, and for $\gamma\geq0$, the spatial endpoint estimate also fails.
However, $U_x(0,t)=0$ for all $t$.
To violate the temporal endpoint estimate for $\gamma>0$, we translate the profile with unbounded speed near $t=0$.
We localize the translation to a shrinking neighborhood of the origin to control the resulting error terms and keep the right-hand side continuous.

\subsection{Organization of the paper}
Section~\ref{sec2} collects the preliminary results.
In Section~\ref{sec3} we use the doubling of variables method to derive estimates for time increments and prove Theorem~\ref{thm1} for $\gamma\geq0$.
Section~\ref{sec4} provides the two estimates used in the singular case.
In Section~\ref{sec5}, we establish \eqref{outline-step} and complete the proof of Theorem~\ref{thm1} for $-1<\gamma<0$.
In Section~\ref{sec 6.5}, we prove Theorem~\ref{thm:ptime} by exploiting the divergence structure of the equation.
Section~\ref{sec7} proves Theorem~\ref{gradthm}. Sections~\ref{sec8} and~\ref{sec9} give the spatial and temporal estimates in Theorem~\ref{forcedthm}.
We construct the counterexamples in Section~\ref{sec10}.

\section{Preliminaries}\label{sec2}

\subsection{Notation, definitions and main assumption}
Let $\Omega\subset\R^{n}$ be a bounded domain and $T>0$.
We denote the space-time cylinder and its parabolic boundary by
\begin{align*}
 \Omega_T&:=\Omega\times(-T,0],\\
 \partial_p\Omega_T
 &:=(\overline{\Omega}\times\{-T\})
   \cup(\partial\Omega\times[-T,0]).
\end{align*}
For $z_0=(x_0,t_0)$ and $r>0$,
we denote the open ball and backward parabolic cylinder by
\begin{align*}
 B_r(x_0)&:=\{x\in\R^n:|x-x_0|<r\},\\
 Q_r(z_0)&:=B_r(x_0)\times(t_0-r^{2},t_0].
\end{align*}
When the center is the origin, we omit it.
Throughout the paper, $C$ and $c$ denote positive constants that may change from line to line.
Unless otherwise stated, they depend only on $n,\lambda,\Lambda$ and $\gamma$.
For two positive quantities $a$ and $b$, we write $a\approx b$ if $cb\leq a\leq Cb$.
We also write $\osc_E v=\textstyle\sup_E v-\inf_E v$.

Let $\mathcal{S}^{n}$ denote the space of real $n\times n$ symmetric matrices. 
For a matrix $X=(X_{ij})$, we denote by $\|X\|$ its operator norm.
For parameters $0<\lambda\leq\Lambda$, the Pucci extremal operators $\mathcal{M}^{\pm}_{\lambda, \Lambda}: \mathcal{S}^{n}\rightarrow \R$ are defined as 
\begin{align*}
\mathcal{M}^{+}_{\lambda, \Lambda}(M):=  \Lambda\sum_{e_i>0}e_{i}+\lambda\sum_{e_{i}<0}e_{i} \quad \text{and} \quad \mathcal{M}^{-}_{\lambda, \Lambda}(M):=  \lambda\sum_{e_{i}>0}e_{i}+\Lambda\sum_{e_{i}<0}e_{i}, 
\end{align*}
where $e_{i}=e_{i}(M)$ are the eigenvalues of $M\in\mathcal{S}^{n}$.

We recall the definitions of second-order superjets and subjets
(see \cite[Section~2]{CIL1992}).

\begin{defn}\label{jets}
Let $U\subset\R^{n+1}$ be open and let $u\colon U\to\R$ be upper semicontinuous.
For $z\in U$, the second-order superjet $J^{2,+}u(z)$ consists of all
$(P,\mathcal X)\in\R^{n+1}\times\mathcal S^{n+1}$ such that
\[
 u(z+h)\leq u(z)+P\cdot h+\tfrac12\langle\mathcal Xh,h\rangle
 +o(|h|^2)\qquad\text{as }h\to0.
\]
A pair $(P,\mathcal X)$ belongs to the limiting (or closed) superjet
$\overline J^{2,+}u(z)$ if there exist $z_j\in U$ and
$(P_j,\mathcal X_j)\in J^{2,+}u(z_j)$ such that
\[
 (z_j,u(z_j),P_j,\mathcal X_j)\to(z,u(z),P,\mathcal X)
 \qquad\text{as }j\to\infty.
\]
For a lower semicontinuous function $v\colon U\to\R$, the subjet $J^{2,-}v(z)$
and the limiting subjet $\overline J^{2,-}v(z)$ are defined analogously
by reversing the first inequality.
\end{defn}

We recall the definition of viscosity solutions to \eqref{forced} following \cite[Definition~2.4]{Yun25} with $\nu=1$, $p=0$ and $\eps=0$ (see also \cite{Dem11,LLY2024,OS97}).

\begin{defn}\label{viscosity}
An upper semicontinuous (resp., lower semicontinuous) function $u\colon Q_1\to\mathbb{R}$ is called a viscosity subsolution (resp., supersolution) of \eqref{forced} if the following conditions hold at every interior point $(x_0,t_0)$ of $Q_1$.
\begin{enumerate}
\item[(i)] For every $\varphi\in C^{2,1}(Q_1)$ such that $u-\varphi$ has a local maximum (resp., minimum) at $(x_0,t_0)$ and $D\varphi(x_0,t_0)\ne0$, we have
\[
 \varphi_t\leq |D\varphi|^\gamma F(D^2\varphi)+f
 \quad \big(\text{resp.,}\;\; \varphi_t\geq |D\varphi|^\gamma F(D^2\varphi)+f\big)\quad\text{at }(x_0,t_0).
\]
\item[(ii)] Let $\delta>0$ be such that $B_\delta(x_0)\times(t_0-\delta,t_0+\delta)\subset Q_1$.
For every $\psi\in C^1(t_0-\delta,t_0+\delta)$ such that
\begin{align*}
 \sup_{|t-t_0|<\delta}
 \Big(\text{resp.,}\;\inf_{|t-t_0|<\delta}\Big)
 \big(u(x,t)-\psi(t)\big)=u(x_0,t_0)-\psi(t_0)
\end{align*}
for all $x\in B_\delta(x_0)$, we have
\[
 \psi'(t_0)\leq f(x_0,t_0)
 \quad \big(\text{resp.,}\;\; \psi'(t_0)\geq f(x_0,t_0)\big).
\]
\end{enumerate}
We say that $u\in C(Q_1)$ is a viscosity solution of \eqref{forced} if $u$ is both a viscosity subsolution and a viscosity supersolution.
\end{defn}

For the parabolic $p$-Laplace equation, we use the following
definition of weak solutions (see \cite[Definition~2.1]{FPS22}).

\begin{defn}\label{weak}
Let $1<p<\infty$. We say that
$u\in C(Q_1)\cap L^p_{\loc}((-1,0);W^{1,p}_{\loc}(B_1))$
is a weak solution of \eqref{p lap} if
\[
 \int_{Q_1}\big(|Du|^{p-2}Du\cdot D\varphi
 -u\varphi_t\big)\,dx\,dt=0
\]
for every $\varphi\in C_c^\infty(B_1\times(-1,0))$.
\end{defn}

We now state our main assumption on $F$.
\begin{enumerate}[label=(A\arabic*),ref=(A\arabic*)]
\item\label{ell} $F(0)=0$ and $F$ is $(\lambda,\Lambda)$-uniformly elliptic, i.e.,
\[
 \M^-(X-Y)\leq F(X)-F(Y)\leq\M^+(X-Y)
 \qquad\text{for all }X,Y\in\mathcal S^n.
\]
\end{enumerate}

\subsection{Preliminary results}

We first extend condition \textup{(ii)} in Definition~\ref{viscosity} to test functions of the form $\psi(t)\pm C|x-x_0|^l$.

\begin{lem}[{cf.~\cite[Lemma~1]{Dem11}}]\label{flat} 
Let $u$ be a viscosity subsolution of \eqref{forced}.
Suppose that, for some $\psi\in C^1$ and $C\geq0$,
\begin{equation}\label{flatcontact}
 \varphi(x,t)=\psi(t)+C|x-x_0|^l,
 \qquad l>\max\left\{2,\frac{2+\gamma}{1+\gamma}\right\},
\end{equation}
touches $u$ from above at an interior point $(x_0,t_0)\in Q_1$.
Then $\psi'(t_0)\leq f(x_0,t_0)$.
The analogous statement holds for supersolutions, with
$\psi(t)-C|x-x_0|^l$ touching $u$ from below and the
inequality reversed.
\end{lem}
\begin{proof}
We follow the proof of \cite[Lemma~1]{Dem11} for subsolutions.
Set $\bar\psi(t)=\psi(t)+(t-t_0)^2$, $P(x)=a|x|^l$ with $a>C$, and, for sufficiently small $r>0$,
\[
 m(x):=\max_{|t-t_0|\leq r}\{u(x,t)-\bar\psi(t)\}.
\]
If $m$ is not constant near $x_0$, the conclusion follows from Definition~\ref{viscosity}\textup{(i)} and the following estimate given by \ref{ell}:
\begin{equation}\label{flatpower}
 |DP(x)|^\gamma|F(D^2P(x))|
 \leq C_{a,l}|x|^{(1+\gamma)l-(2+\gamma)}
 \longrightarrow0\qquad\text{as }x\to0,\ x\ne0.
\end{equation}
Otherwise, $m(x)=m(x_0)$ near $x_0$.
By the contact condition, any $t_x$ attaining $m(x)$ satisfies
\[
 |t_x-t_0|^2\leq C|x-x_0|^l<\delta^2
 \qquad\text{for all }x\in B_\delta(x_0)
\]
for sufficiently small $\delta\in(0,r)$, since $l>2$.
Thus Definition~\ref{viscosity}\textup{(ii)} applies to $\bar\psi$ with radius $\delta$.
\end{proof}

\begin{rmk}
By Lemma~\ref{flat} with $C=0$, condition \textup{(ii)} in Definition~\ref{viscosity} can be replaced by the requirement that $\psi'(t_0)\leq$ (resp., $\geq$) $f(x_0,t_0)$ whenever $u(x,t)-\psi(t)$ has a local maximum (resp., minimum) at $(x_0,t_0)$. We use this equivalent formulation throughout the paper.    
\end{rmk}

The next lemma allows us to use the viscosity inequalities even when the spatial gradient of a test function vanishes. 
We shall use these inequalities when applying the theorem of sums (Lemma~\ref{sums}).

\begin{lem}\label{mult} 
Let $u$ be a viscosity solution of  \eqref{forced} in the sense of Definition~\ref{viscosity}.
Then, in the usual viscosity sense (see \cite[Section~8]{CIL1992}),
$u$ solves \eqref{forced} for $\gamma\geq0$ and
\begin{equation}\label{multiplied}
 |Du|^{-\gamma}(u_t-f)=F(D^2u)
 \qquad\text{for }-1<\gamma<0.
\end{equation}
\end{lem}
\begin{proof}
The argument in \cite[proof of Lemma~2]{Dem11} applies with minor modifications.
\end{proof}

We recall the theorem of sums.
Since the time variables $t$ and $s$ will vary independently in our doubling of variables arguments, we use the elliptic version in $\R^{n+1}$.

\begin{lem}[{\cite[Theorem~3.2]{CIL1992}}]\label{sums} 
Let $U,V\subset\R^{n+1}$ be open and let $u:U\to\R$ and $v:V\to\R$
be upper and lower semicontinuous, respectively.
Suppose that $u(z)-v(w)-\phi(z,w)$ attains a local maximum at
$(z_0,w_0)\in U\times V$, where $\phi$ is of class $C^2$ near $(z_0,w_0)$.
Set $\mathcal A=D^2_{(z,w)}\phi(z_0,w_0)$.
Then, for every $\delta>0$, there exist
$\mathcal X,\mathcal Y\in\mathcal S^{n+1}$ such that
\[
 (D_z\phi,\mathcal X)\in\overline J^{2,+}u(z_0),\qquad
 (-D_w\phi,\mathcal Y)\in\overline J^{2,-}v(w_0)
\]
and
\begin{equation}\label{sumsineq}
 -(\delta^{-1}+\norm{\mathcal A})I_{2n+2}
 \leq\begin{pmatrix}\mathcal X&0\\0&-\mathcal Y\end{pmatrix}
 \leq\mathcal A+\delta\mathcal A^2.
\end{equation}
Here all derivatives of $\phi$ are evaluated at $(z_0,w_0)$.
\end{lem}

\begin{rmk}
Let $X$ and $Y$ denote the spatial blocks of $\mathcal X$ and
$\mathcal Y$, respectively. When applying Lemma~\ref{sums} to sub- and supersolutions, we use
the triples $(\phi_t,D_x\phi,X)$ and $(-\phi_s,-D_y\phi,Y)$
in the viscosity inequalities.
Applying \eqref{sumsineq} to $((\xi,0),(\eta,0))$ for arbitrary
$\xi,\eta\in\R^n$ yields
\[
 \begin{pmatrix}X&0\\0&-Y\end{pmatrix}
 \leq D^2_{(x,y)}\phi(z_0,w_0)+\delta\norm{\mathcal A}^2 I_{2n}.
\]
\end{rmk}

\begin{rmk}[Scaling]
Let $u$ be a viscosity solution of \eqref{forced} and fix $(x_0,t_0)\in Q_1$. 
For $r,A>0$, define
\begin{equation}\label{scale}
v(x,t):=\frac{u(x_0+rx,t_0+r^{2+\gamma}A^{-\gamma}t)}{A}.
\end{equation}
Then $v$ satisfies
\begin{align*}
v_t=|Dv|^\gamma F_{r,A}(D^2v)
 +\frac{r^{2+\gamma}}{A^{1+\gamma}}
 f(x_0+rx,t_0+r^{2+\gamma}A^{-\gamma}t)  \end{align*}
 in the viscosity sense in the rescaled domain, where 
\begin{align*}
F_{r,A}(X):=\frac{r^2}{A}F\left(\frac{A}{r^2}X\right).    
\end{align*}
Note that $F_{r,A}$ satisfies \ref{ell} with the same ellipticity constants as $F$.
\end{rmk}

We shall use the following interior Lipschitz estimate in the spatial variables.

\begin{lem}[{\cite[Lemma~3.3]{Yun25}}]\label{spatial} 
Let $v$ be a viscosity solution of \eqref{forced} in $Q_1$ such that
$\norm{v}_{L^\infty(Q_1)}+\norm{f}_{L^\infty(Q_1)}\leq C_0$.
Then there exists a constant $C=C(n,\lambda,\Lambda,\gamma,C_0)>0$ such that
\[
 \sup_{-1/4\leq t\leq0}[v(\cdot,t)]_{\Lip(B_{1/2})}\leq C.
\]
\end{lem}
\begin{proof}
The estimate follows from \cite[Lemma~3.3]{Yun25} with $\nu=1$ and $p=\eps=0$.
We only note that, in the proof of \cite[Lemma~3.2]{Yun25},
the right-hand side of (3.11) is bounded by $C/\rho$.
Indeed, using the same notation, we deduce from (3.3)--(3.4) therein and the concavity of $\phi$ that
$|q|\geq1$ and
\[
 \rho|q|^{-\gamma}\leq\rho|q|
 =K_1\rho\phi'(\rho)\leq K_1\phi(\rho)\leq2.
\]
Hence (3.11) therein yields $K_1/\rho\leq C/\rho$, a contradiction for sufficiently large $K_1$.
\end{proof}

We next consider the shifted equation
\begin{equation}\label{shift}
 w_t=|p+\nu Dw|^\gamma H(D^2w)+g,
\end{equation}
where $p\in\R^n$, $0<\nu\leq1$, $g$ is bounded and continuous,
and $H$ satisfies \ref{ell}.
As in Remark~2.5 of \cite{Yun25}, we say that $w$ is a
viscosity solution of \eqref{shift} if $V(x,t):=\nu w(x,t)+p\cdot x$
is a viscosity solution of
\begin{equation}\label{unshift}
 V_t=|DV|^\gamma \nu H(\nu^{-1}D^2V)+\nu g.
\end{equation}

The following estimate is uniform in $p$ and $\nu$.

\begin{lem}[{\cite[Corollaries~3.4 and~3.7]{Yun25}}]\label{shiftlip} 
Let $w$ be a viscosity solution to \eqref{shift} in $Q_1$. Suppose that
\[
 \norm{w}_{L^\infty(Q_1)}\leq1,\qquad \norm{g}_{L^\infty(Q_1)}\leq1,\qquad |p|\leq1\leq|p|+\nu.
\]
Then
\[
 \sup_{-1/4\leq t\leq0}[w(\cdot,t)]_{\Lip(B_{1/2})}\leq C
\]
where $C=C(n,\lambda,\Lambda,\gamma)>0$.
\end{lem}
\begin{proof}
If $\nu\geq1/2$, the conclusion follows directly from Corollary~3.4 of \cite{Yun25}.
Otherwise, $1/2<|p|\leq1$, so Corollary~3.7 therein applies.
\end{proof}

We next use Lemma~\ref{shiftlip} to show that the test gradients of a solution are bounded away from zero if the solution is sufficiently close to a nonconstant affine function.

\begin{cor}\label{close} 
Let $p\in\R^n\setminus\{0\}$ and let $v$ be a viscosity solution
of \eqref{eq} in $B_r(z)\times(t-r^2|p|^{-\gamma},t]$.
There exists $\eta=\eta(n,\lambda,\Lambda,\gamma)\in(0,1)$ such that if
\begin{equation}\label{closeplane}
 \sup_{B_r(z)\times(t-r^2|p|^{-\gamma},t]}
 |v(x,s)-c_0-p\cdot(x-z)|\leq\eta r|p|
\end{equation}
for some $c_0\in\R$, then
\[
 [v(\cdot,t)-p\cdot x]_{\Lip(B_{r/2}(z))}\leq\frac{|p|}{2}.
\]
In particular, if $\varphi$ touches $v$ from above or below at $(x,t)$ with $x\in B_{r/2}(z)$, then the corresponding test gradient $\xi:=D\varphi(x,t)$ satisfies
\begin{equation}\label{testbounds}
 \frac{|p|}{2}\leq|\xi|\leq\frac{3|p|}{2}.
\end{equation}
\end{cor}
\begin{proof}
Applying \eqref{scale} to $v-c_0$ with $A=r|p|$, we see that
\[
 V(X,\tau):=\frac{v(z+rX,t+r^2|p|^{-\gamma}\tau)-c_0}{r|p|}
\]
solves \eqref{eq} in $Q_1$ with $F$ replaced by $F_{r,r|p|}$.
Write
\[
 V(X,\tau)=\eta w(X,\tau)+\frac{p}{|p|}\cdot X.
\]
Then \eqref{closeplane} gives $\norm{w}_{L^\infty(Q_1)}\leq1$.
By \eqref{unshift}, $w$ solves \eqref{shift} in $Q_1$ with
$p$ replaced by $p/|p|$, $\nu=\eta$, $g=0$ and
\[
 H(M)=\eta^{-1}F_{r,r|p|}(\eta M)=F_{r,\eta r|p|}(M).
\]
Applying Lemma~\ref{shiftlip} and scaling back, we obtain
\[
 [v(\cdot,t)-p\cdot x]_{\Lip(B_{r/2}(z))}
 =\eta|p|\,[w(\cdot,0)]_{\Lip(B_{1/2})}
 \leq C\eta|p|.
\]
Taking $\eta\leq(2C)^{-1}$ gives the desired Lipschitz bound.

Suppose now that $\varphi$ touches $v$ from above at $(x,t)$ with $x\in B_{r/2}(z)$.
For every unit vector $e$ and all sufficiently small $h>0$,
the preceding Lipschitz estimate and the contact condition give
\[
 -\frac{|p|}{2}h
 \leq v(x+he,t)-v(x,t)-hp\cdot e
 \leq \varphi(x+he,t)-\varphi(x,t)-hp\cdot e.
\]
Dividing by $h$ and letting $h\to0^+$, we obtain $(\xi-p)\cdot e\geq-|p|/2$ for every unit vector $e$.
Hence $|\xi-p|\leq |p|/2$, and \eqref{testbounds} follows from the triangle inequality.
The case of touching from below is analogous.
\end{proof}

\begin{rmk}[Truncation]\label{truncation}
Let $u$ be a viscosity solution of \eqref{eq} and suppose that
$0<m_0\leq|q|\leq G$ for every test gradient $q$ of $u$.
For $\xi\in\R^n$, set
\[
 a(\xi):=\big(\min\{G,\max\{m_0,|\xi|\}\}\big)^{-\gamma}.
\]
Since every test gradient $q$ of $u$ is nonzero and satisfies
$a(q)=|q|^{-\gamma}$, it follows from
Definition~\ref{viscosity}\textup{(i)} that $u$ solves
\begin{equation}\label{boundedcoeff}
 a(Du)u_t=F(D^2u),\qquad
 L^{-1}\leq a\leq L,\qquad [a]_{\Lip(\R^n)}\leq L,
\end{equation}
in the viscosity sense, where $L=L(m_0,G,\gamma)\geq1$.
The same holds for \eqref{shift} with $g=0$ upon replacing
$|q|$ by $|p+\nu q|$ in the hypothesis,
$|\xi|$ by $|p+\nu\xi|$ in the definition of $a$,
and $F$ by $H$ in \eqref{boundedcoeff}.

For $\gamma=0$, Lemma~\ref{mult} implies that every viscosity
solution of \eqref{eq} already satisfies \eqref{boundedcoeff}
with $a\equiv1$.
\end{rmk}

The following interpolation result will be used in Sections~\ref{sec7} and~\ref{sec9}.

\begin{lem}[{\cite[Lemma~3.2]{LLYZ25}}]\label{interp}  
Let $u\in C(Q_1)$, $\alpha,\beta\in(0,1]$ and $C_0>0$. Suppose that
\begin{enumerate}
\item[(i)] $u\in C_x^{1,\alpha}(Q_{1/2})$, i.e.,
\[
 |u(y,t)-u(x,t)-Du(x,t)\cdot(y-x)|
 \leq C_0|x-y|^{1+\alpha}
 \qquad\text{for all }(x,t),(y,t)\in Q_{1/2}.
\]
\item[(ii)] $u\in C_t^\beta(Q_{1/2})$, i.e.,
\[
 |u(x,t)-u(x,s)|\leq C_0|t-s|^\beta
 \qquad\text{for all }(x,t),(x,s)\in Q_{1/2}.
\]
\end{enumerate}
Then
\[
 |Du(x,t)-Du(x,s)|\leq C|t-s|^{\frac{\alpha\beta}{1+\alpha}}
 \qquad\text{for all }(x,t),(x,s)\in Q_{1/4},
\]
where $C>0$ depends only on $\alpha,\beta$ and $C_0$.
\end{lem}

Finally, we record the following estimates for the
parabolic $p$-Laplace equation.

\begin{lem}[{\cite[Theorem~1.1]{IJS19}}]\label{lem:pmod}
Let $1<p<\infty$ and let $u\in C(Q_1)\cap L^\infty(Q_1)$
be a weak solution to \eqref{p lap}.
Then there exists $G\geq1$ depending only on $n,p$ and
$\norm{u}_{L^\infty(Q_1)}$ such that
$\norm{Du}_{L^\infty(Q_{3/4})}\leq G$ and
\begin{equation}\label{eq:pmod}
 |u(x,t)-u(y,s)|\leq G\big(|x-y|+|t-s|^{1/2}\big)
 \qquad\text{for all }(x,t),(y,s)\in\ov Q_{3/4}.
\end{equation}
\end{lem}

\section{Estimates for time increments via the doubling of variables}\label{sec3}

\subsection{Localization of time increments}
In Sections~\ref{sec3}--\ref{sec5} we take $f=0$.
Let $u$ solve \eqref{eq} or \eqref{boundedcoeff} in $Q_1$, with $\norm{u}_{L^\infty(Q_1)}\leq C_0$.
Fix $G\geq1$ such that
\[
 [u(\cdot,t)]_{\Lip(B_{3/4})}\leq G \qquad (-(3/4)^2\leq t\leq0).
\]
For \eqref{eq} this follows from Lemma~\ref{spatial}.
For \eqref{boundedcoeff} we assume this bound.
In this section and Section~\ref{sec4}, constants can also depend on $C_0,G$ and, in \eqref{boundedcoeff}, $L$.
Take $1/2\leq R<R+d\leq3/4$ and $0<h<1/32$.
Recall that $K_R(h)$ is defined as 
\begin{equation}\label{Kdef}
 K_R(h):=\max\left\{1,\
 \sup_{\substack{(x,t),(x,s)\in\ov Q_R\\t-s\geq h}}
 \frac{|u(x,t)-u(x,s)|}{t-s}\right\}.
\end{equation}
We write $M=K_{R+d}(h)$.
Then $1\leq M\leq C/h$ and, for $(x,t),(x,s)\in\ov Q_{R+d}$ with $s\leq t$,
\begin{equation}\label{short}
 |u(x,t)-u(x,s)|\leq
 \begin{cases}
 3Mh & \text{if }0\leq t-s<h,\\
 M(t-s) & \text{if }t-s\geq h.
 \end{cases}
\end{equation}
Indeed, if $0\leq t-s<h$, then either $s-h$ or $t+h$ lies in the time interval of $\ov Q_{R+d}$.
Applying the second bound at this time and using the triangle inequality gives the first bound $3Mh$.

Choose a cutoff function $\chi\in C^\infty$ such that
\begin{equation}\label{cutoff}
\begin{aligned}
 &0\leq\chi\leq4,\qquad \chi=0\ \text{on }\ov Q_R,\qquad
 \chi=4\ \text{on }\partial_p Q_{R+d/2},\\
 &|D\chi|\leq C/d,\qquad \norm{D^2\chi}+|\chi_t|\leq C/d^2 .
\end{aligned}
\end{equation}
Let $g\in C^2([0,h])$ satisfy
\begin{equation}\label{g}
 g(0)=0,\qquad g(h)=Mh,\qquad M/2\leq g'\leq 4M.
\end{equation}
The two choices of $g$ in Proposition~\ref{regular} and Section~\ref{sec5} correspond to different estimates for $K_R$.
For either choice, write
\begin{equation}\label{excess}
 \Phi(y,t,s)=\frac{u(y,t)-u(y,s)-g(t-s)}{Mh}-\chi(y,t),\qquad
 A=\max_{\substack{(y,t)\in\ov Q_{R+d/2}\\0\leq t-s\leq h}}\Phi(y,t,s).
\end{equation}
We take $h/d^2$ sufficiently small in this comparison, so that $s>-(R+d)^2$.
By \eqref{short}--\eqref{g},
\begin{equation}\label{faces}
 0\leq A\leq3,\qquad
 \Phi\leq0\quad\text{if }(y,t)\in\partial_p Q_{R+d/2}
             \text{ or }t-s\in\{0,h\}.
\end{equation}
The lower bound follows by taking $s=t$ in $\ov Q_R$.
Replacing $u$ by $-u$ leaves $M$ unchanged.
Thus a bound $A\leq a$ for each sign gives
\begin{equation}\label{twosigns}
 |u(x,t)-u(x,s)|\leq g(t-s)+aMh
\end{equation}
for all $(x,t),(x,s)\in\ov{Q_R}$ with $0\leq t-s\leq h$.

\subsection{An auxiliary matrix inequality}
The following matrix inequality yields the quadratic term needed to estimate the difference of the coefficients.
All matrix norms below are operator norms.

\begin{lem}\label{gain} 
Let $X,Y\in\mathcal S^n$, $B>0$ and $\eta\geq0$.
Suppose that
\begin{equation}\label{block}
 \begin{pmatrix}X&0\\0&-Y\end{pmatrix}
 \leq B\begin{pmatrix}I&-I\\-I&I\end{pmatrix}+\eta I_{2n}.
\end{equation}
If $\eta\leq B$, then
\begin{equation}\label{strictgain}
 F(Y)-F(X)\geq c\frac{(F(X)_+)^2}{B}-C\eta.
\end{equation}
\end{lem}
\begin{proof}
Testing \eqref{block} against $(v,w)\in\R^n\times\R^n$ gives
\[
 v\cdot Xv-w\cdot Yw\leq B|v-w|^2+\eta(|v|^2+|w|^2).
\]
Taking $v=w$ and then $w=0$ yields
\[
 Y-X+2\eta I\geq0,\qquad X\leq(B+\eta)I.
\]
Let $e$ be a unit eigenvector corresponding to the largest eigenvalue of $X$, and let $\mu$ denote the positive part of this eigenvalue.
Choose $w=e$ and $v=(1+\mu/B)e$. Since $0\leq\mu\leq2B$, we obtain
\[
 e\cdot(Y-X)e\geq
 \frac{\mu^2}{B}+\frac{\mu^3}{B^2}-10\eta .
\]
Since $Y-X+2\eta I\geq0$, uniform ellipticity gives
\begin{align*}
 F(Y)-F(X)&\geq\lambda\tr(Y-X+2\eta I)-2n\Lambda\eta
 \geq\lambda\frac{\mu^2}{B}-C\eta,\\
 F(X)&\leq F(\mu I)\leq n\Lambda\mu .
\end{align*}
This proves \eqref{strictgain}.
\end{proof}

\subsection{An estimate at an interior maximum}
Let $J\in C^2(\mathbb R^n)$ be a spatial penalty function to be specified later.
For $\mu>0$, define
\begin{equation}\label{objective}
\Psi(x,t,y,s) =  u(x,t)-u(y,s)-g(t-s)-Mh\chi(y,t)-J(x-y)-\frac{\mu}{-t}.
\end{equation}
Suppose that $\Psi$ attains a local maximum at
$(x,t,y,s)$ satisfying
\begin{equation}\label{range}
 (x,t),(y,s)\in Q_{R+d},\qquad (y,t)\in Q_{R+d/2},
 \qquad t<0,\qquad 0<t-s<h.
\end{equation}
By fixing $(y,s)$ and $(x,t)$, respectively, we obtain a test function touching $u$ from above at $(x,t)$ and one touching $u$ from below at $(y,s)$.
Denote their spatial gradients by $p$ and $q$, and their time derivatives by $\tau_1$ and $\tau_2$, respectively.
Then
\begin{equation}\label{slopes}
\begin{aligned}
 &p=DJ(x-y),\quad q=p-Mh\,D\chi(y,t),\qquad |p|,|q|\leq G,\\
 &\tau_1=g'(t-s)+Mh\chi_t(y,t)+\mu/t^2\geq M/3,\qquad \tau_2=g'(t-s) \leq 4M.
\end{aligned}
\end{equation}
Here $|p|,|q|\leq G$ by the spatial Lipschitz continuity of $u$, and $\tau_1\geq M/3$ by \eqref{cutoff} and \eqref{g}, provided that $h/d^2$ is sufficiently small.

We next use Lemma~\ref{gain} to estimate the error arising from the two different gradients $p,q$.

\begin{lem}\label{contact} 
Suppose that $\Psi$ attains an interior local maximum at $(x,t,y,s)$ as above, and let $p$ and $q$ be as in \eqref{slopes}.
If $u$ solves \eqref{eq} with $\gamma\ne0$, assume that $p,q\ne0$ and set $a(\xi)=|\xi|^{-\gamma}$.
Otherwise, let $a$ be as in \eqref{boundedcoeff}, with $a\equiv1$ when $\gamma=0$.
Then $\norm{D^2J}>0$ and
\begin{equation}\label{key}
 \frac{M a(p)^2}{\norm{D^2J}}
 \leq C\left(\frac{h}{d^2}(1+a(p))+|a(q)-a(p)|\right),
\end{equation}
where $D^2J=D^2J(x-y)$.
\end{lem}
\begin{proof}
The upper test function at $(x,t)$ gives
\[
 F(D^2J)\geq \tau_1 a(p)\geq (M/3)a(p)>0.
\]
Since $F(0)=0$, this implies $\norm{D^2J}>0$.

We next apply Lemma~\ref{sums} to the independent variables $(x,t)$ and $(y,s)$.
Let $\mathcal X,\mathcal Y\in\mathcal S^{n+1}$ be the corresponding matrices and let $X,Y\in\mathcal S^n$ denote their spatial blocks, respectively.
Then we obtain
\begin{equation}\label{jet}
 F(X)\geq \tau_1a(p),\qquad F(Y)\leq \tau_2a(q).
\end{equation}
Let $\mathcal A$ be the full Hessian of the penalty in \eqref{objective} at the maximum and set $\eta=\delta\norm{\mathcal A}^2$.
Restricting the upper bound $\mathcal A+\delta\mathcal A^2$ to the spatial
variables and moving the localization term to the left-hand side, we have 
\begin{align*}
 \begin{pmatrix}X&0\\0&-Y-Mh\,D^2\chi\end{pmatrix}
 \leq \begin{pmatrix}D^2J&-D^2J\\-D^2J&D^2J\end{pmatrix}+\eta I_{2n}\leq \norm{D^2J}\begin{pmatrix}I&-I\\-I&I\end{pmatrix}+\eta I_{2n}.
\end{align*}
Here $D^2\chi$ is evaluated at $(y,t)$, and the last inequality follows
from $D^2J\leq\norm{D^2J}I$.
For sufficiently small $\delta>0$, we have
$\eta\leq\norm{D^2J}$.
Moreover, by \eqref{slopes} and \eqref{jet},
$F(X)\geq (M/3)a(p)>0$.
Applying Lemma~\ref{gain} to $X$ and $Y+Mh\,D^2\chi$, we obtain
\begin{align*}
 c\frac{M^2a(p)^2}{\norm{D^2J}}
 &\leq F(Y+Mh\,D^2\chi)-F(X)+C\eta\\
 &\leq F(Y)-F(X)+CMh/d^2+C\eta\\
 &\leq \tau_2\big(a(q)-a(p)\big)+(\tau_2-\tau_1)a(p)+CMh/d^2+C\eta .
\end{align*}
Here the second inequality follows from \ref{ell} and \eqref{cutoff}.
Using $0<\tau_2\leq4M$ and $\tau_2-\tau_1\leq CMh/d^2$ and letting $\delta\downarrow0$, we obtain \eqref{key}.
\end{proof}

\subsection{Choice of the spatial penalty}
For $0<\sigma\leq1$ and $\zeta>0$, let
\begin{equation}\label{penalty}
 J(v)=\frac{\sigma}{1+\sigma}\,\frac{|v|^{1+1/\sigma}}{\zeta^{1/\sigma}}.
\end{equation}
Writing $p=DJ(v)$, we have
\begin{equation}\label{power}
 |v|=\zeta |p|^\sigma,\qquad
 \norm{D^2J(v)}=\frac{|p|^{1-\sigma}}{\sigma\zeta}.
\end{equation}
Let $N>0$ be a sufficiently large constant to be fixed in Lemma~\ref{interior}.
We choose $\sigma$ and $\zeta$ as follows.
\begin{equation}\label{choices}
\begin{array}{c|c|c}
 \text{equation} & \sigma & \zeta\\ \hline
 \eqref{eq},\ \gamma>0 & \min\{1,\gamma\} & Nh/d^2\\[2pt]
 \eqref{boundedcoeff}\ \text{(including }\gamma=0\text{)} & 1 & Nh/d^2\\[2pt]
 \eqref{eq},\ -1<\gamma<0 & (1+\gamma)/2 & \dfrac{N}{M}\left(\dfrac{Mh}{d^2}\right)^\sigma
\end{array}
\end{equation}
For $\gamma>0$, the choice of $J$ and $\sigma$ is motivated by the Bernstein argument in \cite[Lemma~4.1]{LLYZ25}.
Indeed, the Legendre transform of $J$ is given by
\[
 J^*(p)=\frac{\zeta}{1+\sigma}|p|^{1+\sigma},
\]
where $1+\sigma=2-\beta$ for $\beta=\max\{1-\gamma,0\}$.
Thus the exponent of $|Du|$ in $J^*(Du)$ coincides with that in the auxiliary function used in their Bernstein argument.
We note that the quadratic term obtained from Lemma~\ref{gain} is analogous to the one arising from formally differentiating $J^*(Du)$ in the Bernstein argument, since $\norm{D^2J(v)}^{-1}\approx\norm{D^2J^*(p)}$ for $p=DJ(v)\ne0$.
In fact, neglecting the perturbation $\mu/(-t)$, we formally have
\[
 \sup_{x,s}\Psi(x,t,y,s)
 \approx g^*(u_t(y,t))+J^*(Du(y,t))-Mh\chi(y,t),
\]
where $g^*$ denotes the Legendre transform of $g$.
See \cite{BK26} for a related construction.
Moreover, the condition $\gamma+\beta\geq1$ in \cite{LLYZ25} corresponds precisely to $\sigma\leq\gamma$.

For $-1<\gamma<0$, the condition $\sigma\leq\gamma$ is no longer compatible with $\sigma>0$.
In particular, the factor $|p|^{\gamma-\sigma}$ arising in \eqref{balance} below cannot be controlled by the spatial Lipschitz estimate.
We instead exploit two competing bounds obtained from the viscosity inequality and Lemma \ref{gain}.
Choosing $\sigma$ so that $1+\gamma-\sigma=\sigma$,
we obtain from \eqref{upper} and \eqref{balance} that
\[
M\zeta\leq C\min\left\{|p|^\sigma,\frac{Mh}{d^2}|p|^{\sigma-1}\right\}
\leq C\left(\frac{Mh}{d^2}\right)^\sigma.
\]
Since $0<\sigma<1$, the two terms in the minimum are respectively increasing and decreasing in $|p|$, and their minimum is maximized at $|p|=Mh/d^2$. This motivates the choice of $\zeta$ in \eqref{choices}. 

\begin{lem}\label{interior} 
If $N$ is sufficiently large and $h/d^2$ is sufficiently small, then $\Psi$ cannot attain an interior local maximum at a point satisfying \eqref{range}.
\end{lem}
\begin{proof}
Suppose that \eqref{objective} attains a local maximum at $(x,t,y,s)$ satisfying \eqref{range}, and let $p$ and $q$ be as in \eqref{slopes}.
We first consider \eqref{boundedcoeff}, which includes the case $\gamma=0$ of \eqref{eq}.
Then we have
\[
 \norm{D^2J(x-y)}=1/\zeta,\qquad a(p)\approx 1,\qquad
 |a(q)-a(p)|\leq C\frac{Mh}{d} .
\]
Thus Lemma~\ref{contact} gives
\[
 M\zeta=N\frac{Mh}{d^2}
 \leq C\left(\frac{h}{d^2}+\frac{Mh}{d}\right)
 \leq C\frac{Mh}{d^2},
\]
which is a contradiction for sufficiently large $N$.

We now consider \eqref{eq} with $\gamma\ne0$.
Suppose first that $p=0$, so that $x=y$.
For $\gamma>0$, applying Lemma~\ref{mult} to the upper test function at $(x,t)$ yields $\tau_1\leq0$.
For $-1<\gamma<0$, the exponent in \eqref{penalty} satisfies
\[
 1+\frac{1}{\sigma} =1+\frac{2}{1+\gamma} >\frac{2+\gamma}{1+\gamma}.
\]
Thus $\tau_1\leq0$ by Lemma~\ref{flat}.
In either case, we obtain a contradiction to \eqref{slopes}.

Suppose now that $p\ne0$.
The upper test function at $(x,t)$ gives $cM|p|^{-\gamma} \leq  F(D^2J)$, and hence \eqref{power} yields
\begin{equation}\label{upper}
 M |p|^{-\gamma}\leq C |p|^{1-\sigma}/\zeta,\qquad
 M\zeta\leq C |p|^{1+\gamma-\sigma}.
\end{equation}
By the choice of $\sigma$ and $\zeta$ in \eqref{choices}, it follows that
\[
\begin{aligned}
 M\zeta&=M\frac{Nh}{d^2}
 \leq C|p|^{1+\gamma-\sigma}\leq C|p|
 &&(\gamma>0),\\
 M\zeta&=N\left(\frac{Mh}{d^2}\right)^\sigma
 \leq C|p|^\sigma
 &&(-1<\gamma<0).
\end{aligned}
\]
Here we used $\sigma\leq\gamma$ and $|p|\leq G$ for $\gamma>0$, and $1+\gamma-\sigma=\sigma$ for $-1<\gamma<0$.
In either case, $|p|\geq cNMh/d^2$.
Thus, for sufficiently large $N$,
\begin{equation}\label{pclose}
 |p|\geq \frac{Mh}{d^2},\qquad
 |p-q|\leq C\frac{Mh}{d}\leq \frac{Cd}{N}|p|\leq \frac{|p|}{2} .
\end{equation}
In particular, $q\ne0$, and the mean value theorem gives
\[
 \bigl||q|^{-\gamma}-|p|^{-\gamma}\bigr|\leq C\frac{Mh}{d}|p|^{-\gamma-1}.
\]
Thus, applying Lemma~\ref{contact} with $a(p)=|p|^{-\gamma}$ and $\norm{D^2J}=|p|^{1-\sigma}/(\sigma\zeta)$, we obtain
\[
 M\zeta |p|^{\sigma-1-2\gamma}
 \leq C\left(
 \frac{h}{d^2}(1+|p|^{-\gamma})
 +\frac{Mh}{d}|p|^{-\gamma-1}
 \right).
\]
Dividing both sides by $|p|^{\sigma-1-2\gamma}$, we obtain
\begin{equation}\label{balance}
 M\zeta\leq C\frac{Mh}{d^2}|p|^{\gamma-\sigma}
 \left(\frac{|p|^{1+\gamma}+|p|}{M}+d\right)
 \leq C\frac{Mh}{d^2}|p|^{\gamma-\sigma},
\end{equation}
where we used $|p|\leq G$, $M\geq1$ and $1+\gamma>0$.
In view of \eqref{choices} and \eqref{balance}, we obtain
\[
\begin{aligned}
 M\zeta&=N\frac{Mh}{d^2}
 \leq C\frac{Mh}{d^2}|p|^{\gamma-\sigma}
 \leq C\frac{Mh}{d^2}
 &&(\gamma>0),\\
 M\zeta&=N\left(\frac{Mh}{d^2}\right)^\sigma
 \leq C\frac{Mh}{d^2}|p|^{\sigma-1}
 \leq C\left(\frac{Mh}{d^2}\right)^\sigma
 &&(-1<\gamma<0).
\end{aligned}
\]
Here we used $\gamma-\sigma\geq0$ and $|p|\leq G$ in the first
case, and $\gamma-\sigma=\sigma-1<0$ and \eqref{pclose}
in the second.
In either case, this is a contradiction for sufficiently large $N$.
\end{proof}

\subsection{A lower bound for spatial increments near the maximum}

We next use Lemma~\ref{interior} to show that if $\Phi$ has a positive maximum, then a sufficiently large spatial increment must occur at a point where $\Phi$ is nearly maximal.

\begin{prop}\label{compare} 
Let $J$ be given by \eqref{penalty} with $\sigma$ and $\zeta$ as in \eqref{choices}, and let $N$ and $h/d^2$ be as in Lemma~\ref{interior}.
Suppose that $A>0$, with $A$ as in \eqref{excess}.
Then for every $0<\eps<A$ and $0<r\leq d/4$, there exist $(y,t,s)$ as in \eqref{excess} and $x\in\ov B_r(y)$ such that
\begin{equation}\label{separation}
 \Phi(y,t,s)\geq A-\eps,\qquad
 u(x,t)-u(y,t)\geq\min\big\{\eps Mh+J(x-y),\, J(r)\big\}.
\end{equation}
\end{prop}
\begin{proof}
Observe that $\Psi$ in \eqref{objective} can be rewritten as
\[
 \Psi (x,t,y,s) = Mh\,\Phi(y,t,s)+u(x,t)-u(y,t)-J(x-y)-\frac{\mu}{-t}.
\]
We maximize $\Psi$ over all $(y,t,s)$ as in \eqref{excess} with $t<0$ and all $x\in\mathbb R^n$ subject to
\[
 \Phi(y,t,s)\geq A-\eps,\qquad |x-y|\leq r.
\]
The maximum, denoted by $m_\mu$, is attained since $\Psi\to-\infty$ as $t\uparrow0$.
Taking $x=y$ and letting $\mu\downarrow0$, we obtain $\liminf_{\mu\downarrow0}m_\mu\geq Mh\,A$ by continuity.

Let $(x,t,y,s)$ be a maximum point of $\Psi$.
Since $\Phi(y,t,s)\geq A-\eps>0$, it follows from \eqref{faces} and $r\leq d/4$ that \eqref{range} holds.
Hence, by Lemma~\ref{interior}, we must have
\[
 \Phi(y,t,s)=A-\eps
 \qquad\text{or}\qquad
 |x-y|=r.
\]
In either case, we obtain
\begin{align*}
 u(x,t)-u(y,t)
 &\geq m_\mu-Mh\,\Phi(y,t,s)+J(x-y)\\
 &=m_\mu-Mh\,A+Mh(A-\Phi(y,t,s))+J(x-y)\\
 &\geq m_\mu-Mh\,A
 +\min\{\eps Mh+J(x-y),J(r)\}.
\end{align*}
Passing to a convergent subsequence of the maximum points as $\mu\downarrow0$, we obtain \eqref{separation}.
\end{proof}

For $\gamma\geq0$, the lower bound in \eqref{separation} contradicts the spatial Lipschitz estimate for a suitable choice of $\eps$ and $r$ when $M$ is sufficiently large.
For $-1<\gamma<0$, we use this lower bound to locate a region where the equation is uniformly parabolic.

\subsection{Lipschitz continuity in time for $\gamma\geq0$}\label{nonneg}

We first recall the following elementary iteration lemma.

\begin{lem}\label{weight}
Let $K$ be a nonnegative bounded function on $[1/2,3/4)$.
Suppose that there exist $C_1\geq0$, $m>0$ and $q\in(0,1)$ such that
\[
 K(R)\leq qK(R+d)+C_1d^{-m}
\]
for all $1/2\leq R<R+d<3/4$.
Then $K(1/2)\leq C(q,m)C_1$.
\end{lem}
\begin{proof}
Set $J=\sup_R(3/4-R)^m K(R)$. Taking $d=\eta(3/4-R)$ gives
\[
 J\leq q(1-\eta)^{-m}J+C_1\eta^{-m}.
\]
Choose $\eta>0$ so that $q(1-\eta)^{-m}<1$ and use $K(1/2)\leq4^mJ$.
\end{proof}

We now establish the interior Lipschitz estimate in time for $\gamma\geq0$.
We also prove the corresponding estimate for solutions of \eqref{boundedcoeff}, which will be used in Section~\ref{sec4}.

\begin{prop}\label{regular} 
Let $u$ be a viscosity solution to either \eqref{eq} with $\gamma\geq0$ or \eqref{boundedcoeff} in $Q_1$ such that $\norm{u}_{L^\infty(Q_1)}\leq C_0$.
In the case of \eqref{boundedcoeff}, we further assume the spatial Lipschitz bound $G$ on $Q_{3/4}$.
Then
\begin{equation}\label{annLip}
 |u(x,t)-u(x,s)|\leq C|t-s|
\end{equation}
for all $(x,t),(x,s)\in\ov Q_{1/2}$.
\end{prop}
\begin{proof}
We first prove that for all $R,d,h$ as in \eqref{Kdef},
\begin{equation}\label{regstep}
 K_R(h)\leq\max\{C_1d^{-3},\tfrac34 K_{R+d}(h)\},
\end{equation}
where $C_1>0$ is a sufficiently large constant to be chosen later.
Since $K_R(h)\leq M$, we may assume that $M>C_1d^{-3}$.
Since $M\leq C/h$,
\[
 h/d^3\leq C/C_1.
\]
We choose the time penalty $g$ to have slope $M/2$ on $[0,h/2]$ while satisfying $g(h)=Mh$.
A convenient choice is
\[
 g(\tau)=\frac{M}{2}\tau+\frac{M}{2h^2}(2\tau-h)_+^3,
 \qquad 0\leq\tau\leq h.
\]
Then $g$ satisfies \eqref{g} and $g(\tau)=M\tau/2$ for $0\leq\tau\leq h/2$.

We claim that $A\leq1/16$.
In both cases, $\zeta=Nh/d^2$ by \eqref{choices}, and hence
\[
 \frac{\zeta}{d}=\frac{Nh}{d^3}\leq\frac{CN}{C_1},\qquad
 \frac{\zeta}{Mh}=\frac{N}{Md^2}\leq\frac{N}{C_1}.
\]
Let $r=d/4$.
By the spatial Lipschitz estimate and the first inequality above, for $C_1$ sufficiently large we have
\[
 u(x,t)-u(y,t)\leq Gr
 <\frac{\sigma}{1+\sigma}\left(\frac{r}{\zeta}\right)^{1/\sigma}r=J(r)
\]
whenever $|x-y|\leq r$.
Moreover, by the second inequality and the Legendre transform of $J$, we have
\[
 u(x,t)-u(y,t)-J(x-y)
 \leq\sup_{v\in\R^n}\{G|v|-J(v)\}
 =\frac{\zeta G^{1+\sigma}}{1+\sigma}
 <\frac{Mh}{16}.
\]
These two estimates contradict \eqref{separation} with $\eps=1/16$ if $A>1/16$.
Hence $A\leq1/16$.

Recalling that $g(\tau)=M\tau/2$ on $[0, h/2]$, we obtain from \eqref{twosigns} that
\[
 |u(x,t)-u(x,s)|
 \leq\frac{1}{2}M(t-s)+\frac{1}{16}Mh
 \leq\frac{3}{4}M(t-s)
\]
for all $(x,t),(x,s)\in\ov Q_R$ with $h/4\leq t-s\leq h/2$.
For $t-s\geq h$, we divide $[s,t]$ into subintervals of length between $h/4$ and $h/2$.
Summing the preceding estimate over these subintervals gives $K_R(h)\leq \frac{3}{4}M$.
This proves \eqref{regstep}.

Since $K_R(h)\leq C/h$ for each fixed $h>0$, we may apply Lemma~\ref{weight} to \eqref{regstep} with $q=3/4$ and $m=3$ to obtain $K_{1/2}(h)\leq C$ uniformly in $h$.
Letting $h\downarrow0$, we conclude \eqref{annLip}.
\end{proof}

\begin{proof}[Proof of Theorem~\ref{thm1} for $\gamma\geq0$]
Estimate \eqref{goal} follows from Proposition~\ref{regular} with $C_0=\norm{u}_{L^\infty(Q_1)}$.
The estimate for the weak time derivative follows from absolute continuity on each time interval and Fubini's theorem.
\end{proof}

We explain why the preceding argument does not directly extend to the singular case.
For $\gamma\geq0$, the proof of Proposition~\ref{regular} relies on the smallness of $\zeta/(Mh)$.
For $-1<\gamma<0$, however, by \eqref{choices},
\[
 \frac{\zeta}{Mh}
 =\frac{N}{Md^{2\sigma}}(Mh)^{\sigma-1},
 \qquad \sigma=\frac{1+\gamma}{2}<1.
\]
Since we only have $Mh \leq C$ and $Mh$ may be arbitrarily small, taking $M$ sufficiently large does not guarantee that $\zeta/(Mh)$ is small uniformly in $h$.
Consequently, the spatial Lipschitz estimate alone no longer suffices to derive a contradiction from \eqref{separation}.
In the following sections, we exploit this lower bound to locate a region where the equation is uniformly parabolic.

\section{Auxiliary estimates for the singular case}\label{sec4}

For $\gamma=-k\in(-1,0)$, Lemma~\ref{mult} allows us to rewrite \eqref{eq} as $|Du|^ku_t=F(D^2u)$ in the viscosity sense, even at critical points.
In this section, we establish two auxiliary estimates for time increments that will be used in the proof of Theorem~\ref{thm1} in the singular case.
We first derive a viscosity inequality for time increments.
We then establish a H\"older estimate for time increments when the coefficient of $u_t$ is bounded away from zero.

\subsection{A viscosity inequality for time increments}
Since the time increments $u(x,t)-u(x,s)$ share the same spatial variable, the Jensen--Ishii lemma cannot be applied directly.
We therefore double the spatial variables with a quadratic penalty and use the spatial Lipschitz continuity of $u$ to control the resulting gradients.
The following lemma will be used to estimate time increments and to justify the comparison with a radial barrier in Section~\ref{sec5}.

\begin{lem}\label{common} 
Let $a\colon\R^n\to[0,\infty)$ be continuous.
Let $u$ be a viscosity solution of
\[
 a(Du)u_t=F(D^2u)
\]
in neighborhoods of $(x_0,t_0)$ and $(x_0,s_0)$.
Assume that $u$ is Lipschitz continuous in space with Lipschitz constant $G$ in these neighborhoods.
Suppose that, for some $\psi\in C^2$,
\[
    u(x,t)-u(x,s)-\psi(x,t,s)
\]
attains a local maximum at $(x_0,t_0,s_0)$.
Then there exist $p_1,p_2\in\R^n$ such that
\begin{equation}\label{commonjet}
 \begin{aligned}
 &|p_i|\leq G,\qquad p_1-p_2=D\psi,\\
 &a(p_1)\psi_t+a(p_2)\psi_s\leq\M^+(D^2\psi),
 \end{aligned}
\end{equation}
where all derivatives of $\psi$ are evaluated at
$(x_0,t_0,s_0)$.
\end{lem}
\begin{proof}
Without loss of generality, we may assume that the local maximum is strict.
For $\eta>0$, let $(x_\eta,y_\eta,t_\eta,s_\eta)$ be
a maximum point of
\[
 u(x,t)-u(y,s)-\psi(x,t,s)-\frac{|x-y|^2}{2\eta}
\]
in a sufficiently small closed neighborhood of
$(x_0,x_0,t_0,s_0)$.
Comparing with $y=x_\eta$, we obtain $|x_\eta-y_\eta|\leq 2G\eta$.
It follows from the strictness of the maximum that $(x_\eta,y_\eta,t_\eta,s_\eta)\to(x_0,x_0,t_0,s_0)$ as $\eta\to 0$.
Set
\[
    p_1^\eta=\frac{x_\eta-y_\eta}{\eta}+D\psi,
    \qquad
    p_2^\eta=\frac{x_\eta-y_\eta}{\eta},
\]
where the derivatives of $\psi$ are evaluated at $(x_\eta,t_\eta,s_\eta)$.
By the spatial Lipschitz continuity of $u$, we have $|p_i^\eta|\leq G$ for $i=1,2$.
For each $\varepsilon>0$, Lemma~\ref{sums} and the
viscosity inequalities yield $X,Y\in\mathcal S^n$ such that
\[
 a(p_1^\eta)\psi_t\leq F(X),\qquad -a(p_2^\eta)\psi_s\geq F(Y), \qquad X-Y\leq D^2\psi+\varepsilon I.
\]
Subtracting the first two inequalities and using uniform ellipticity, we obtain
\[
 a(p_1^\eta)\psi_t+a(p_2^\eta)\psi_s
 \leq F(X)-F(Y)
 \leq\M^+(D^2\psi+\varepsilon I).
\]
Letting $\varepsilon\to0$ and then $\eta\to0$ along a subsequence such that $p_i^\eta\to p_i$, we obtain \eqref{commonjet}.
\end{proof}

\subsection{A H\"older estimate for time increments}
For $\tau\geq0$ write $$\delta_\tau u(x,t)=u(x,t)-u(x,t-\tau).$$
The following lemma shows that the H\"older seminorm of $\delta_\tau u$ in time is controlled by its $L^\infty$ norm, uniformly in $\tau$.

\begin{lem}\label{relative} 
Let $u$ be a viscosity solution to \eqref{boundedcoeff} in $Q_1$ with $\norm{u}_{L^\infty(Q_1)}\leq C_0$.
Assume that $u$ is Lipschitz continuous in space with
Lipschitz constant $G$ in $Q_{3/4}$.
Then, for $0<\tau\leq1/16$ and $(x,t),(x,s)\in Q_{1/4}$, we have
\begin{equation}\label{holder}
 |\delta_\tau u(x,t)-\delta_\tau u(x,s)|
 \leq C|t-s|^\theta\norm{\delta_\tau u}_{L^\infty(Q_{1/2})}
\end{equation}
for some $C>0$ and $\theta\in(0,1)$ depending only on $n,\lambda,\Lambda,C_0,G,L$.
\end{lem}
\begin{proof}
Since $0<\tau\leq1/16$, both $(x,t)$ and $(x,t-\tau)$ belong to $Q_{5/8}$ whenever $(x,t)\in Q_{1/2}$.
Applying Proposition~\ref{regular}, we obtain a uniform time Lipschitz estimate for $u$ in $Q_{5/8}$.

Set $v=\delta_\tau u$ and suppose that $v-\phi$ attains a strict local maximum at an interior point $(x_0,t_0)$ of $Q_{1/2}$ for some $C^2$ function $\phi$.
For $\eta>0$, let $(x_\eta,t_\eta,s_\eta)$ be a maximum
point of
\[
 u(x,t)-u(x,s)-\phi(x,t)-\frac{(t-s-\tau)^2}{2\eta}
\]
in a sufficiently small closed neighborhood of $(x_0,t_0,t_0-\tau)$.
Then $(x_\eta,t_\eta,s_\eta) \to(x_0,t_0,t_0-\tau)$ as $\eta \to 0$.
Set $b_\eta=(t_\eta-s_\eta-\tau)/\eta$.
Since $b_\eta$ is the derivative of a test function touching $u(x_\eta,\cdot)$ from below at $s_\eta$, the time Lipschitz estimate yields $|b_\eta|\leq C$.
By Lemma~\ref{common}, there exist $p_1,p_2\in\R^n$ with $p_1-p_2=D\phi$ such that
\[
    a(p_1)(\phi_t+b_\eta)-a(p_2)b_\eta
    \leq \M^+(D^2\phi).
\]
Since $a$ is Lipschitz continuous and $|b_\eta|\leq C$,
we obtain
\[
 a(p_1)\phi_t\leq\M^+(D^2\phi)+b_\eta \big(a(p_2)-a(p_1)\big)
 \leq \M^+(D^2\phi)+C|D\phi|.
\]
Dividing by $a(p_1)$, using $L^{-1}\leq a(p_1)\leq L$, and letting $\eta\to0$, we obtain the viscosity subsolution inequality for $v$.
Applying the same argument to $-u$, we conclude that
\[
 \mathcal M^-_{\lambda_*,\Lambda_*}(D^2v)-C|Dv|
 \leq v_t\leq\mathcal M^+_{\lambda_*,\Lambda_*}(D^2v)+C|Dv|
 \quad\text{in }Q_{1/2},
\]
where $\lambda_*=\lambda/L$ and $\Lambda_*=\Lambda L$.
The Krylov--Safonov estimate \cite{KS81}, in the form of \cite[Theorem~2.1]{CK15}, yields \eqref{holder}, where $\theta$ is half the parabolic H\"older exponent.
\end{proof}

\section{Time increments in the singular range}\label{sec5}

Let $k=-\gamma\in(0,1)$ and let $u$ be a viscosity solution to \eqref{eq} in $Q_1$ with $\osc_{Q_1}u\leq1$.
We choose $\sigma$, $\zeta$ and $J$ as in \eqref{choices}.
For the time penalty in \eqref{excess}, we now take
\begin{equation}\label{linearg}
 g(\tau)=M\tau\quad \text{for } 0\leq\tau\leq h,
\end{equation}
where $M=K_{R+d}(h)$.
Our aim is to estimate $K_R(h/2)$ in terms of $K_{R+d}(h)$ by obtaining an upper bound for $A$ defined in \eqref{excess}.

\begin{prop}\label{drop}
There exist $\nu,\theta>0$ and $C>0$, depending only on $n,\lambda,\Lambda$ and $k$, such that for all sufficiently small $h>0$ and $1/2\leq R<R+d\leq3/4$, where $d=h^\nu$,
\begin{equation}\label{away}
 A\leq Cd^\theta .
\end{equation}
Consequently,
\begin{equation}\label{rec}
 K_R(h/2)\leq (1+Cd^\theta)K_{R+d}(h).
\end{equation}
\end{prop}
Throughout this section, we take $d=h^\nu$, where $\nu=\nu(k)\in(0,1/2)$ is chosen sufficiently small as in the proof of Lemma~\ref{pickpoint}.
We also assume that $h>0$ is sufficiently small depending only on $n,\lambda,\Lambda$ and $k$.

\subsection{A lower bound for the spatial oscillation}

We first rescale $u$ to obtain a function $v$ for which intervals of length $h$ become intervals of unit length and the corresponding bound $Mh$ becomes one.
In view of \eqref{scale}, the corresponding spatial scale $r_0$ is determined by
\begin{equation}\label{intrinsic}
 r_0^{2-k}(Mh)^k=h .
\end{equation}
The following lemma shows that, near a point where $\Phi$ is close to $A$, the rescaled solution has a spatial oscillation of at least $d$ in a ball of radius $d^2$.
In particular, the ratio of the spatial oscillation to the radius of the ball is at least $1/d$.

\begin{lem}\label{pickpoint} 
Suppose that $A>d$.
Then there exist $(y_0,t_0)$ and $\ell_0\in(0,1)$ such that the rescaled solution
\begin{equation}\label{unitinc}
 v(x,t)=\frac{u(y_0+r_0x,t_0+ht)-u(y_0,t_0)}{Mh}
\end{equation}
satisfies
\begin{equation}\label{steep}
 A_0\geq A-d,\qquad \osc_{\ov B_{d^2}}v(\cdot,0)\geq d,
\end{equation}
where $A_0=\delta_{\ell_0}v(0,0)-\ell_0$.
\end{lem}

\begin{proof}
We apply Proposition~\ref{compare} with $\eps=d$ and $r=d^2r_0$.
Indeed, since $M\geq1$, it follows from \eqref{intrinsic} that $r_0\leq h^{\frac{1-k}{2-k}}$.
Thus $r\leq d^2\leq d/4$, and $h/d^2=h^{1-2\nu}$ is sufficiently small.
By Proposition~\ref{compare}, there exist $(y_0,t_0,s_0)$ and $x_0\in\ov B_{d^2r_0}(y_0)$ such that
\begin{align*}
 \Phi(y_0,t_0,s_0)\geq A-d, \quad 
 u(x_0,t_0)-u(y_0,t_0)\geq\min\{dMh,J(d^2r_0)\}.
\end{align*}
Set $\ell_0=(t_0-s_0)/h$ and define $v$ by \eqref{unitinc}.
Since $\Phi(y_0,t_0,s_0)>0$, we have $0<\ell_0<1$
by \eqref{faces}.
Recalling that $g(\tau)=M\tau$ and $\chi\geq0$, we obtain from \eqref{excess} that
\[
 A_0=\frac{u(y_0,t_0)-u(y_0,s_0)-M(t_0-s_0)}{Mh}=\Phi(y_0,t_0,s_0)+\chi(y_0,t_0)\geq A-d.
\]
Furthermore,
\[
 \osc_{\ov B_{d^2}}v(\cdot,0)=\frac{\osc_{\ov B_{d^2r_0}(y_0)}u(\cdot,t_0)}{Mh}
 \geq\frac{u(x_0,t_0)-u(y_0,t_0)}{Mh}
 \geq\min\left\{d,\frac{J(d^2r_0)}{Mh}\right\}.
\]
It remains to show that $J(d^2r_0)\geq dMh$.
By \eqref{intrinsic} and $2\sigma=1-k$, we have $Mr_0=(Mh/r_0)^{2\sigma}$.
Hence, by \eqref{penalty} and \eqref{choices},
\[
 \frac{J(d^2r_0)}{Mh}
 =\frac{\sigma N^{-1/\sigma}}{1+\sigma}\,
   \frac{d^{4+2/\sigma}}{r_0} \geq c h^{\nu(4+2/\sigma)-(1-k)/(2-k)}.
\]
We choose $\nu>0$ sufficiently small so that $\nu(4+2/\sigma)<(1-k)/(2-k)$.
Then the exponent of $h$ is negative, and the desired inequality follows.
\end{proof}

Assume henceforth that $A>d$ and let $v$ be as in Lemma~\ref{pickpoint}.
By \eqref{scale}, $v$ solves \eqref{eq} with a rescaled operator, still denoted by $F$.

For the subsequent rescalings, we shall need estimates for the time increments of $v$ on a sufficiently long time interval, namely $[-5h^{-k},0]$.
We first verify that
\[
 (y_0+r_0x,t_0+ht)\in\ov Q_{R+d/2}
 \qquad\text{for all }(x,t)\in\ov B_4\times[-5h^{-k},0].
\]
Indeed, since $\Phi(y_0,t_0,s_0)>0$, it follows from
\eqref{short} and \eqref{excess} that $\chi(y_0,t_0)<3$.
Moreover, by \eqref{cutoff} and the choice of $\nu$,
\begin{equation}\label{cutoffvariation}
 |\chi(y_0+r_0x,t_0+ht)-\chi(y_0,t_0)|
 \leq C\left(\frac{r_0}{d}+\frac{h^{1-k}}{d^2}\right)
 \leq d.
\end{equation}
The inclusion follows since $\chi=4$ on
$\partial_p Q_{R+d/2}$.

We now show that, whenever $(x,t)$ and $(x,t-\ell)$
belong to $\ov B_4\times[-5h^{-k},0]$,
\begin{equation}\label{unitbounds}
 |\delta_\ell v(x,t)|\leq
 \begin{cases}
  3 & (0\leq\ell<1),\\
  \ell & (\ell\geq1),
 \end{cases}
 \qquad
 \delta_\ell v(x,t)-\ell\leq A_0+2d
 \quad(0\leq\ell\leq1).
\end{equation}
The first estimate follows directly from \eqref{short}
and \eqref{unitinc}.
For the second, we use \eqref{excess}, \eqref{linearg}
and \eqref{cutoffvariation} to obtain
\begin{align*}
 \delta_\ell v(x,t)-\ell
 &=\Phi(y_0+r_0x,t_0+ht,t_0+h(t-\ell))
   +\chi(y_0+r_0x,t_0+ht)\\
 &\leq A+\chi(y_0,t_0)+d\\
 &\leq\Phi(y_0,t_0,s_0)+\chi(y_0,t_0)+2d\\
 &=A_0+2d.
\end{align*}
In particular, the second estimate implies that the quantity $\delta_\ell v-\ell$ is within $2d$
of its supremum at $(x,t,\ell)=(0,0,\ell_0)$.

\subsection{Choosing the spatial scale}

For $s>0$, write $\Omega(s)=\osc_{\ov B_s}v(\cdot,0)$.
The function $v(rx,0)/\Omega(r)$ has oscillation one in $\ov B_1$ and oscillation $\Omega(4r)/\Omega(r)$ in $\ov B_4$.
In view of \eqref{scale}, the corresponding intrinsic time scale is given by
\begin{equation}\label{BT}
 T=r^{2-k}\Omega(r)^k=r^2B^k, \qquad B=\frac{\Omega(r)}r.
\end{equation}
We need to choose $r$ small while keeping $T$ sufficiently large.
Although Lemma~\ref{pickpoint} gives $\Omega(d^2)/d^2\geq1/d$, this only yields $T\geq d^{4-k}$ at the scale $r=d^2$.
We shall find a larger radius $r$ for which $T$ is sufficiently large and $\Omega(4r)\leq C\Omega(r)$.

\begin{lem}\label{select} 
There exists $r\in[d^{k/4},d^{k/8}]$ such that
\begin{equation}\label{doubling}
 \Omega(4r)\leq C\Omega(r),\qquad T\geq c d^{-k/2}.
\end{equation}
\end{lem}
\begin{proof}
Fix $s\in[d^{k/4},d^{k/8}]$ and set $a=\max\{1,\Omega(s)\}$.
Since $v(0,0)=0$, it follows from \eqref{unitbounds} that
\[
 |v(x,t)|\leq |v(x,t)-v(x,0)|+|v(x,0)| \leq 3+s^{2-k}a^k+\Omega(s)\leq Ca
 \qquad\text{in } B_s\times(-s^{2-k}a^k,0],
\]
where we used $a\geq1$ and $k<1$.
Applying Lemma~\ref{spatial} to $v(sx,s^{2-k}a^kt)/a$, we obtain $[v(\cdot,0)]_{\Lip(B_{s/2})}\leq Ca/s$.
Since $d^2<s/2$, Lemma~\ref{pickpoint} yields
\[
 d\leq\Omega(d^2) \leq 2d^2[v(\cdot,0)]_{\Lip(B_{s/2})} \leq C\frac{a}{s}d^2.
\]
Hence, $a\geq cs/d\geq cd^{k/4-1}>1$, so that $a=\Omega(s)$ and $\Omega(s)/s\geq c/d$.
Thus, for any $r\in[d^{k/4},d^{k/8}]$, we have
\[
 T=r^{2-k}\Omega(r)^k\geq cr^2d^{-k}\geq cd^{-k/2}.
\]

It remains to find $r\in[d^{k/4},d^{k/8}]$ such that $\Omega(4r)\leq C\Omega(r)$.
Set $s_j=4^jd^{k/4}$ and let $m$ be the largest integer such that $s_m\leq d^{k/8}$.
Then
\[
 \prod_{j=0}^{m-1}
 \frac{\Omega(s_{j+1})}{\Omega(s_j)}
 =\frac{\Omega(s_m)}{\Omega(s_0)}
 \leq\frac1{hd},
\]
since $\Omega(s_0)\geq d$ and $\Omega(s_m)\leq1/(Mh)$.
Consequently, for some $0\leq j<m$,
\[
 \frac{\Omega(4s_j)}{\Omega(s_j)}
 \leq (hd)^{-1/m} =\exp\left(\frac{(1+1/\nu)\log(1/d)}{m}\right)\leq C,
\]
where the last inequality follows from $h=d^{1/\nu}$
and $m\approx\log(1/d)$.
Taking $r=s_j$ completes the proof.
\end{proof}

\subsection{A region of nondegeneracy}

To apply Lemma~\ref{relative}, we need to find a ball on which the spatial gradient is bounded away from zero uniformly in time.
The following lemma shows that such a ball exists provided that the spatial oscillation of the solution in $B_1$ at time zero is normalized to one and its variation in time is sufficiently small.
The proof relies on a compactness argument and Corollary~\ref{close}.

\begin{lem}\label{patch}
For every $C_0\geq1$ there are $\eps_*>0$, $\rho\in(0,1/8)$ and $m_0>0$, depending only on $n,\lambda,\Lambda,k$ and $C_0$ with the following property.
Let $H\geq1$ and let $V$ be a viscosity solution to \eqref{eq} in $B_4\times(-H-4,0]$ satisfying
\begin{equation}\label{vertical}
 \osc_{B_1}V(\cdot,0)=1,\qquad \osc_{B_4}V(\cdot,0)\leq C_0,\qquad
 \sup_{B_4\times(-H-4,0]}|V(X,\tau)-V(X,0)|\leq\eps_* .
\end{equation}
Then $V$ is Lipschitz continuous in space with Lipschitz
constant at most $C$ in $B_3\times[-H-3,0]$.
Moreover, there is $z\in B_1$ such that every test
gradient $p$ of $V$ satisfies
\begin{equation}\label{patchbounds}
 m_0\leq |p|\leq C
 \quad\text{in } B_{4\rho}(z)\times[-H-2,0].
\end{equation}
\end{lem}

\begin{proof}
Taking $\eps_*\leq1$, we obtain from \eqref{vertical} that $\norm{V-V(0,0)}_\infty\leq C_0+1$.
Applying Lemma~\ref{spatial} to $V-V(0,0)$, we obtain the desired spatial Lipschitz estimate.
This also yields the upper bound in \eqref{patchbounds}.

To prove the lower bound, we argue by contradiction.
Suppose that for each $j$ there exist $H_j\geq1$ and a viscosity solution $V_j$ to \eqref{eq} in $B_4\times(-H_j-4,0]$ satisfying \eqref{vertical} with $\eps_*=1/j$, such that for every $z\in B_1$ there is a test gradient of $V_j$ of norm less than $1/j$ at some point in $B_{4/j}(z)\times[-H_j-2,0]$.
By the spatial Lipschitz estimate and the Arzel\`a--Ascoli theorem, up to a subsequence,
\[
 V_j(\cdot,0)\longrightarrow V_\infty \quad\text{uniformly on }\ov B_2, \qquad V_\infty\in\Lip(B_2),\qquad \osc_{B_1}V_\infty=1 .
\]
By Rademacher's theorem, there exists a differentiability point $z\in B_1$ such that $p=DV_\infty(z)\ne0$, since otherwise $V_\infty$ would be constant in $B_1$.
Let $\eta$ be as in Corollary~\ref{close}.
By the differentiability of $V_\infty$ at $z$, we may choose $s\in(0,1/4)$ sufficiently small so that $s^2|p|^k\leq1$ and
\[
 \sup_{X\in B_s(z)}
 |V_\infty(X)-V_\infty(z)-p\cdot(X-z)|\leq\frac{1}{2}\eta s|p|.
\]
On the other hand, by \eqref{vertical},
\[
 \sup_{B_2\times(-H_j-4,0]}
 |V_j(X,\tau)-V_\infty(X)|
 \leq\frac1j+\norm{V_j(\cdot,0)-V_\infty}_{L^\infty(B_2)}
 \longrightarrow0.
\]
Consequently, for all sufficiently large $j$,
\[
 |V_j(X,\tau)-V_\infty(z)-p\cdot(X-z)|
 \leq\eta s|p|
 \quad\text{in } B_s(z)\times[-H_j-3,0].
\]
Since $s^2|p|^k\leq1$, we may apply Corollary~\ref{close} in $B_s(z)\times(\tau-s^2|p|^k,\tau]$ for every $\tau\in[-H_j-2,0]$.
It follows from \eqref{testbounds} that every test gradient of $V_j$ in $B_{s/2}(z)\times[-H_j-2,0]$ has norm at least $|p|/2$.
This contradicts the choice of $V_j$ for sufficiently large $j$, since $4/j<s/2$ and $1/j<|p|/2$.
\end{proof}

\subsection{Time increments in a nondegenerate region}

Let $r$ be as in Lemma~\ref{select} and let $B$ and $T$ be given by \eqref{BT}.
The key observation is that, after normalizing the spatial oscillation at scale $r$, the solution varies little in time due to the large spatial slope $B$.
To apply Lemma~\ref{patch}, we consider the rescaled solution
\begin{equation}\label{V}
 V(X,\tau)=\frac{v(rX,T\tau)}{rB},
 \qquad (X,\tau)\in B_4\times(-1/r-4,0] .
\end{equation}
We take $H=1/r$ so that the function $-r\tau$ appearing in the barrier argument below equals one at $\tau=-H$.
Since $\Omega(r)\leq1/h$ and $r\leq1$, we have
\[
 \left(\frac1r+4\right)T
 \leq5r^{1-k}\Omega(r)^k\leq5h^{-k}.
\]
Thus $V$ is well defined on this cylinder and solves \eqref{eq} with a rescaled operator by \eqref{scale}.
We now verify \eqref{vertical}.
Since $rB=\Omega(r)$, it follows from \eqref{doubling} that
\[
 \osc_{B_1}V(\cdot,0)=1,\qquad
 \osc_{B_4}V(\cdot,0)=\frac{\Omega(4r)}{\Omega(r)}\leq C.
\]
Moreover, since $|\tau|\leq5/r$ and $T\geq1$, we obtain from \eqref{unitbounds} that
\[
 |V(X,\tau)-V(X,0)|
 \leq\frac{3+T|\tau|}{rB}
 \leq C\frac{T}{r^2B}
 =\frac{C}{B^{1-k}}
 \leq Cd^{1-k},
\]
where we used $T=r^2B^k$ and $B\geq c/d$.
Since $k<1$, the last quantity is bounded by $\eps_*$ for sufficiently small $d$.
Lemma~\ref{patch} therefore yields a ball $B_{4\rho}(z)$ on which \eqref{patchbounds} holds throughout $[-1/r-2,0]$.

We now use the H\"older estimate in Lemma~\ref{relative} to compare a time increment with the average of consecutive increments of the same length.

\begin{lem}\label{average} 
There exist $C>0$ and $\theta_0\in(0,1)$, depending only on $n,\lambda,\Lambda$ and $k$, such that
\begin{equation}\label{averaged}
 |\delta_\ell v(rX,T\tau)|\leq\ell+CT^{-\theta_0}
\end{equation}
for all $X\in\ov B_\rho(z)$, $-1/r\leq\tau\leq0$
and $0\leq\ell\leq1$.
\end{lem}
\begin{proof}
Write $(x,t)=(rX,T\tau)$ and let $0<\ell\leq1$. 
By \eqref{patchbounds}, we may truncate the coefficient $|p|^k$ as in \eqref{boundedcoeff} in $Q_\rho(X,\tau)$.
Moreover, $V$ is uniformly bounded by \eqref{vertical} and $V(0,0)=0$, and is Lipschitz continuous in space by Lemma~\ref{patch}.
We may therefore apply Lemma~\ref{relative} to $V$ in $Q_\rho(X,\tau)$ after rescaling this cylinder to $Q_1$.

Let $0\leq s\leq1$.
Since $T\geq cd^{-k/2}$, both $\ell/T$ and $s/T$ are less than $\rho^2/16$ for sufficiently small $d$.
Hence, by \eqref{V} and \eqref{holder},
\begin{align*}
 |\delta_\ell v(x,t)-\delta_\ell v(x,t-s)|
 &=rB\left|\delta_{\ell/T}V(X,\tau)
 -\delta_{\ell/T}V(X,\tau-s/T)\right|\\
 &\leq CrB\left(\frac{s}{\rho^2T}\right)^{\theta_0}
 \norm{\delta_{\ell/T}V}_{L^\infty(Q_{\rho/2}(X,\tau))}\\
 &\leq CT^{-\theta_0},
\end{align*}
where the last inequality follows from $rB|\delta_{\ell/T}V|\leq3$ by \eqref{unitbounds}.

Let $j$ be the smallest positive integer such that $j\ell\geq1$.
Since $i\ell<1$ for $0\leq i<j$, we may apply the preceding estimate with $s=i\ell$.
Averaging over $i$ and using \eqref{unitbounds}, we obtain
\begin{align*}
 |\delta_\ell v(x,t)|
 &\leq\frac1j\left|\sum_{i=0}^{j-1}
 \delta_\ell v(x,t-i\ell)\right|+\frac1j\sum_{i=0}^{j-1}
 \left|\delta_\ell v(x,t)-\delta_\ell v(x,t-i\ell)\right|\\
 &\leq\frac{|v(x,t)-v(x,t-j\ell)|}{j}+CT^{-\theta_0}\leq\ell+CT^{-\theta_0}.
\end{align*}
\end{proof}

\subsection{Comparison with a radial barrier}

Lemma~\ref{average} provides an improved estimate for the time increments in a ball, but it may not contain the origin.
To obtain an estimate at the origin, we compare the time increments with a radial barrier centered at $z$, using \eqref{averaged} on the inner boundary of an annulus and \eqref{unitbounds} on the outer boundary.
This will yield an estimate of the form
\[
 A_0\leq(1-\kappa)A_0+C(r+T^{-\theta_0})
\]
for some universal constant $\kappa\in(0,1)$.

\begin{proof}[Proof of Proposition~\ref{drop}]
For convenience, we use the rescaled coordinates $X=x/r$ and $\tau=t/T$ throughout the proof.
We may assume that $A>d$, since otherwise \eqref{away} holds for any $\theta\in(0,1]$.
Recall from Lemma~\ref{pickpoint} that
\[
 A-d\leq A_0=\delta_{\ell_0}v(0,0)-\ell_0.
\]
If $|z|\leq\rho$, then \eqref{averaged} with $X=0$ and $\tau=0$ gives $A_0\leq CT^{-\theta_0}$.
We therefore consider the case $|z|>\rho$.
Since $z\in B_1$, the origin belongs to the annulus $B_{3/2}(z)\setminus\ov B_\rho(z)$.

Choose $m>0$ sufficiently large so that $\lambda(m+1)>\Lambda(n-1)$ and define 
\[
 P(X)=\frac{\rho^{-m}-|X-z|^{-m}}
 {\rho^{-m}-(3/2)^{-m}}.
\]
Then we have $P=0$ on $\partial B_\rho(z)$ and $P=1$ on $\partial B_{3/2}(z)$.
A direct computation gives
\[
\M^+(D^2P)\leq-c,\qquad |DP|\leq C
 \qquad\text{in } B_{3/2}(z)\setminus\ov B_\rho(z).
\]
Set $A_1=A_0+2r$.
Since $r\geq d$, we have $A_1\geq A_0+2d$ and $A_1/r\geq2$.
We claim that for sufficiently large $C_2$,
\begin{equation}\label{comparison}
 v(x,t)-v(x,s)-(t-s)
 \leq A_1\left(P(X)-r\tau\right)
 +C_2T^{-\theta_0}
\end{equation}
whenever
\begin{equation}\label{comparison cond}
    X\in\ov B_{3/2}(z)\setminus B_\rho(z), \quad -1/r\leq \tau \leq0, \quad 0\leq t-s\leq1.
\end{equation}
We first consider the boundary cases.
If $X\in\partial B_\rho(z)$, the desired estimate follows from \eqref{averaged} with $\ell=t-s$.
If $X\in\partial B_{3/2}(z)$ or $\tau=-1/r$, then $P(X)-r\tau\geq1$, while the left-hand side is bounded above by $A_0+2d\leq A_1$ by \eqref{unitbounds}.
Finally, if $t-s\in\{0,1\}$, the left-hand side is nonpositive by \eqref{unitbounds}.

Suppose, to the contrary, that \eqref{comparison} fails.
For sufficiently small $\mu>0$, set
\[
 \psi(x,t,s)=t-s+A_1\big(P(X)-r\tau\big)
 +C_2T^{-\theta_0}+\frac{\mu}{-t}.
\]
Then $v(x,t)-v(x,s)-\psi(x,t,s)$ attains a positive maximum at an interior point of the region in \eqref{comparison cond}.
Since $|X|\leq|X-z|+|z|<5/2$ and $s/T=\tau-(t-s)/T>-1/r-3$, both $(X,t/T)$ and $(X,s/T)$ lie in $B_3\times(-1/r-3,0)$.
Thus, by Lemma~\ref{patch} and $v(x,t)=rB\,V(x/r,t/T)$, $v$ is Lipschitz continuous in space with Lipschitz constant $CB$ in neighborhoods of $(x,t)$ and $(x,s)$.

By Lemmas~\ref{mult} and~\ref{common} with $a(p)=|p|^k$, there exist $p_1,p_2\in\R^n$ such that
\begin{gather*}
 |p_i|\leq CB,\qquad p_1-p_2=\frac{A_1}{r}DP(X),\\
 |p_1|^k\left(1-\frac{rA_1}{T}+\frac{\mu}{t^2}\right)-|p_2|^k
 \leq\frac{A_1}{r^2}\M^+(D^2P(X))\leq-\frac{cA_1}{r^2}.
\end{gather*}
Dropping the nonnegative term involving $\mu$ and using
$\big||p_1|^k-|p_2|^k\big|\leq|p_1-p_2|^k$, we obtain
\begin{align*}
 \frac{cA_1}{r^2}
 \leq\frac{rA_1}{T}|p_1|^k+|p_1-p_2|^k\leq C\frac{rA_1B^k}{T}
       +C\left(\frac{A_1}{r}\right)^k
 \leq C\frac{A_1}{r},
\end{align*}
where we used $T=r^2B^k$, $A_1/r\geq2$ and $k<1$.
Thus $c\leq Cr$, which is impossible for sufficiently small $d$ since $r\leq d^{k/8}$.
This proves \eqref{comparison}.

Since $\rho<|z|<1$, we have
\[
 P(0)\leq
 \frac{\rho^{-m}-1}{\rho^{-m}-(3/2)^{-m}}
 =:1-\kappa<1,
\]
for some universal $\kappa>0$.
Evaluating \eqref{comparison} at $(x,t,s)=(0,0,-\ell_0)$, we obtain
\[
 A_0\leq(1-\kappa)(A_0+2r)+C_2T^{-\theta_0}.
\]
Consequently, in both cases,
\[
 A_0\leq C(r+T^{-\theta_0}).
\]
Combining this with \eqref{steep} and \eqref{doubling}, we conclude that
\[
 A\leq A_0+d\leq C(d+r+T^{-\theta_0})\leq Cd^\theta,
 \qquad \theta=\min\{k/8,k\theta_0/2\}.
\]
Finally, applying \eqref{away} to both $u$ and $-u$
and using \eqref{twosigns}, we obtain
\[
 |u(x,t)-u(x,s)|\leq M(t-s)+Cd^\theta Mh
 \leq (1+Cd^\theta)M(t-s),
\]
for $(x,t),(x,s)\in\ov Q_R$ with $h/2\leq t-s\leq h$.
For $t-s\geq h$, the desired estimate follows directly from the definition of $M$.
This proves \eqref{rec}.
\end{proof}

\subsection{Lipschitz continuity in time for $-1<\gamma<0$}\label{sec6}

We now complete the proof of Theorem~\ref{thm1} in the singular case by iterating \eqref{rec} along the dyadic sequence $h_j=2^{-j}h_0$.

\begin{lem}\label{iterate} 
Let $-1<\gamma<0$ and let $u$ be a viscosity solution to \eqref{eq} in $Q_1$ with $\osc_{Q_1}u\leq1$.
Then
\[
 \sup_{0<h<1/32}K_{1/2}(h)\leq C,
\]
where $C=C(n,\lambda,\Lambda,\gamma)>0$.
\end{lem}

\begin{proof}
Let $\nu$ and $\theta$ be as in Proposition~\ref{drop}.
Choose $h_0\in(0,1/32)$ sufficiently small so that \eqref{rec} holds for all $0<h\leq h_0$ and
\[
 \sum_{j=0}^\infty h_j^\nu=\frac{h_0^\nu}{1-2^{-\nu}}<\frac14 .
\]
For each $m\geq1$, applying \eqref{rec} successively with $h=h_{m-1},\ldots,h_0$, we obtain
\begin{align*}
 K_{1/2}(h_m)
 &\leq K_{\frac12+\sum_{j=0}^{m-1}h_j^\nu}(h_0)
 \prod_{j=0}^{m-1}(1+Ch_j^{\nu\theta})
 \\&\leq K_{3/4}(h_0)
 \exp\left(C\sum_{j=0}^{m-1}h_j^{\nu\theta}\right)
 \leq\frac1{h_0}
 \exp\left(\frac{Ch_0^{\nu\theta}}{1-2^{-\nu\theta}}\right),
\end{align*}
where we used $\osc_{Q_1}u\leq1$ in the last inequality.
Since the right-hand side is independent of $m$ and $K_{1/2}(h)$ is nonincreasing in $h$, the conclusion follows.
\end{proof}

\begin{proof}[Proof of Theorem~\ref{thm1} for $-1<\gamma<0$]
Fix $(x,t)\in Q_{1/2}$ and set $A=\max\{1,2\norm{u}_{L^\infty(Q_1)}\}$ and $r= A^{\gamma/(2+\gamma)}/2$.
Since $\gamma<0$, we have $r\leq1/2$ and
$r^{2+\gamma}A^{-\gamma}=2^{-(2+\gamma)}$.
Thus, by \eqref{scale}, the function
\[
 v(y,\tau)=\frac{u(x+ry,t+2^{-(2+\gamma)}\tau)}{A}
\]
solves \eqref{eq} in $Q_1$ and satisfies $\osc_{Q_1}v\leq1$.
By Lemma~\ref{iterate} and \eqref{Kdef}, we have $|v(0,0)-v(0,-\tau)|\leq C\tau$ for $0<\tau<1/4$.
Scaling back, we have
\[
 |u(x,t)-u(x,s)|\leq CA(t-s)
 \qquad\text{whenever }0<t-s<2^{-(4+\gamma)}.
\]
Subdividing the time interval if necessary yields \eqref{goal}.
The estimate for the weak time derivative follows as in the case $\gamma\geq0$.
\end{proof}

\section{Time Lipschitz estimate for the parabolic $p$-Laplacian}
\label{sec 6.5}

Let $u$ be as in Theorem~\ref{thm:ptime} and let $G$ be as in
Lemma~\ref{lem:pmod}. Throughout this section, $C$ and $c$ depend only
on $n,p$ and $\norm{u}_{L^\infty(Q_1)}$.
Our aim is to establish \eqref{rec} with $\theta=1$.

\subsection{Auxiliary estimates for time increments}

Recall the definition of $K_R(h)$ in \eqref{Kdef}.
For $1/2\leq R<R+d\leq3/4$ and $0<h<1/32$,
set $M=K_{R+d}(h)$.
We set
\begin{equation}\label{eq:pW}
 v(x,t):=\frac{u(x,t)-Mt}{Mh},\qquad
 W(x,t,s):=(v(x,t)-v(x,s))_+
 =\frac{(u(x,t)-u(x,s)-M(t-s))_+}{Mh}.
\end{equation}
We omit the dependence on $x$ whenever convenient.
For $(x,t),(x,s)\in\ov Q_{R+d}$ with $s<t$, it follows from
\eqref{short} that
\[
 0\leq W(t,s)\leq3,\qquad
 W(t,s)=0\quad\text{if }t-s\geq h.
\]
We denote
\[
 A(\xi):=
 \begin{cases}
 |\xi|^{p-2}\xi & \text{if }\xi\ne0,\\
 0 & \text{if }\xi=0.
 \end{cases}
\]

We use the following two estimates to derive an $L^m$ estimate for $W$.
The first controls the terms involving the spatial gradient of the cutoff.
The second controls the mixed term arising when we compare
$W(t,s)$ and $W(\tau,s)$ for $s<\tau<t$.

\begin{lem}\label{lem:pflux}
Set $q=\min\{p,2\}$ and $q'=q/(q-1)$.
For $(x,t),(x,s)\in Q_{R+d}$ with $s<t$, define
\[
 F(x,t,s):=\frac{A(Du(x,t))-A(Du(x,s))}{Mh},
\qquad E(x,t,s):=F(x,t,s)\cdot\big(Dv(x,t)-Dv(x,s)\big).
\]
Then $E(x,t,s)\geq0$ and
\begin{equation}\label{eq:pflux1}
 |F(x,t,s)|^{q'}\leq C(Mh)^{2-q'}E(x,t,s).
\end{equation}
Moreover, for all $(x,s),(x,\tau),(x,t)\in Q_{R+d}$
with $s<\tau<t$, we have
\begin{equation}\label{eq:pflux2}
 -F(x,\tau,s)\cdot\big(Dv(x,t)-Dv(x,s)\big)
 \leq C\big(E(x,\tau,s)+E(x,t,s)\big).
\end{equation}
\end{lem}

\begin{proof}
The nonnegativity of $E$ follows from the monotonicity of $A$.
To prove \eqref{eq:pflux1}, it suffices to consider the case
$F(x,t,s)\ne0$.
Let $p'=p/(p-1)$ and note that $q'=\max\{p',2\}$.
Set $a=A(Du(x,t))$ and $b=A(Du(x,s))$.
By Lemma~\ref{lem:pmod}, we have $|a|,|b|\leq G^{p-1}$.
Since $A^{-1}(\xi)=|\xi|^{p'-2}\xi$ for $\xi\ne0$,
applying Lemma~3 in \cite{DHW23} to $A^{-1}$ with
exponent $p'$ and $\kappa=0$, we obtain
\begin{align*}
 (Mh)^2 E(x,t,s)
 &=\big(A(Du(x,t))-A(Du(x,s))\big)
   \cdot\big(Du(x,t)-Du(x,s)\big)\\
 &=(A^{-1}(a)-A^{-1}(b))\cdot(a-b)\\
 &\geq c(|a|+|a-b|)^{p'-2}|a-b|^2\\
 &\geq c|a-b|^{q'}
 =c(Mh)^{q'}|F(x,t,s)|^{q'},
\end{align*}
where the last inequality follows from $|a-b|\leq |a|+|a-b|$
if $p'\geq2$, and from $|a|+|a-b|\leq 3G^{p-1}$ if $p'<2$.
This proves \eqref{eq:pflux1}.

For \eqref{eq:pflux2}, let $V(\xi)=|\xi|^{(p-2)/2}\xi$
for $\xi\ne0$ and $V(0)=0$.
Applying Lemma~4 in \cite{DHW23} with $\kappa=0$, $\delta=1$ and
$(\xi_1,\xi_2,\xi_3)=(Du(x,\tau),Du(x,s),Du(x,t))$, we obtain
\begin{align*}
 &-(Mh)^2 F(x,\tau,s)\cdot(Dv(x,t)-Dv(x,s))\\
 &\quad=\big(A(Du(x,\tau))-A(Du(x,s))\big)
        \cdot\big(Du(x,s)-Du(x,t)\big)\\
 &\quad\leq |V(Du(x,\tau))-V(Du(x,s))|^2
        +C|V(Du(x,s))-V(Du(x,t))|^2\\
 &\quad\leq C(Mh)^2\big(E(x,\tau,s)+E(x,t,s)\big),
\end{align*}
where the last inequality follows from Lemma~3 in \cite{DHW23}.
Dividing by $(Mh)^2$ proves \eqref{eq:pflux2}.
\end{proof}

\subsection{An $L^m$ estimate for time increments}

To obtain a pointwise bound for $W$, we first establish an $L^m$ estimate.  
Since $W(x,t,s)=0$ for $t-s\geq h$, we consider the region
\[
 \mathcal D_r:=\{(x,s,t):x\in B_r,\
 -r^2<s<t<\min\{s+h,0\}\}
\]
for $R\leq r\leq R+d$.

\begin{lem}\label{lem:pmoment}
Let $1/2\leq R<R+d\leq3/4$ and $0<h<1/32$,
and let $W$ be as in \eqref{eq:pW}.
Then for every integer $m\geq3$, we have
\begin{equation}\label{eq:pmoment}
 \norm{W}_{L^m(\mathcal D_{R+d/2})}
 \leq C_m\frac{h^{(q-1)/2}}{d},
\end{equation}
where $q=\min\{p,2\}$ and $C_m$ depends only on
$n,p,m$ and $\norm{u}_{L^\infty(Q_1)}$.
\end{lem}

\begin{proof}
Fix an integer $m\geq3$ and set $\mathcal D=\mathcal D_{R+d}$.
Choose a smooth cutoff $\eta=\eta(x,s)$ supported away from
$\partial_p Q_{R+d}$ such that
\[
 0\leq\eta\leq1,\qquad
 \eta=1\quad\text{on }Q_{R+d/2},\qquad
 d|D\eta|+d^2|\eta_s|\leq C.
\]
We define
\[
 I_j:=\int_{\mathcal D}(\eta W)^j\quad\text{for }j\geq1,
 \qquad
 \mathcal E_m:=\int_{\mathcal D}\eta^m W^{m-2}E.
\]
To estimate $\mathcal E_m$ and $I_m$, we first derive an identity from the weak formulation.
By Corollary~2.5 in \cite{FPS22}, we have
$u_t\in L^2_{\loc}(B_1\times(-1,0))$.
Since $A(Du)$ is bounded by Lemma~\ref{lem:pmod}, it follows from Definition~\ref{weak} and a standard density argument that, omitting the dependence on $x$,
\begin{equation}\label{eq:pweakdiff}
 \int_{B_{R+d}}\big(v_t(t)-v_t(s)\big)\phi\,dx
 =-\int_{B_{R+d}}F(t,s)\cdot D\phi\,dx
\end{equation}
for almost every $(s,t)$ with $-(R+d)^2<s<t<0$ and every $\phi\in W^{1,2}_0(B_{R+d})$.
We also note that $v$ is Lipschitz continuous in space by \eqref{eq:pmod} and that $v(x,\cdot)$ is locally absolutely continuous for almost every $x\in B_{R+d}$.
Thus we may apply the chain rule in both space and time.
For every $-(R+d)^2<T<0$, we have
$v_t\in L^2(B_{R+d}\times(-(R+d)^2,T))$.
This, together with the bounds on $W$, $F$ and $Dv$, ensures that the integrands below are absolutely integrable when all time variables are restricted to $(-(R+d)^2,T)$.

We first estimate $\mathcal E_m$ and then use this estimate to bound $I_m$.

\smallskip
\noindent\textit{Claim 1 (Energy estimate).} We have
\begin{equation}\label{eq:penergy}
 \mathcal E_m\leq C_m\frac{h^{q-2}}{d^2}I_{m-2}.
\end{equation}
For $0<\ell<h$ and $-(R+d)^2<s<-\ell$, we write
\[
 W_\ell:=W(s+\ell,s),\qquad
 F_\ell:=F(s+\ell,s),\qquad
 E_\ell:=E(s+\ell,s).
\]
For fixed $s,\ell$, $W_\ell$ is Lipschitz continuous in space by \eqref{eq:pmod}, and hence $\eta^m W_\ell^{m-1}\in W^{1,2}_0(B_{R+d})$.
Taking $\phi=\eta^m W_\ell^{m-1}$ in \eqref{eq:pweakdiff}
with $t=s+\ell$ and using the chain rule in space and time,
we obtain
\begin{equation}\label{eq:ptest1}
\begin{aligned}
 \frac1m\int_{B_{R+d}}\eta^m\partial_s(W_\ell^m)\,dx
 &=-\int_{B_{R+d}}F_\ell\cdot
 D(\eta^m W_\ell^{m-1})\,dx\\
 &=-(m-1)\int_{B_{R+d}}\eta^m W_\ell^{m-2}E_\ell\,dx
 -m\int_{B_{R+d}}(\eta W_\ell)^{m-1}
 F_\ell\cdot D\eta\,dx,
\end{aligned}
\end{equation}
for almost every $(s,\ell)$, where we have used
\begin{align*}
 \frac1m\partial_s(W_\ell^m)
 &=W_\ell^{m-1}\big(v_t(s+\ell)-v_t(s)\big),\\
 F_\ell\cdot D(W_\ell^{m-1})
 &=(m-1)W_\ell^{m-2}F_\ell\cdot
 \big(Dv(s+\ell)-Dv(s)\big)=(m-1)W_\ell^{m-2}E_\ell
\end{align*}
which hold almost everywhere.

For $T<0$ sufficiently close to $0$, integrating by parts
in $s$ and using that $\eta=0$ near $s=-(R+d)^2$, we obtain
\begin{align*}
 \frac1m\int_{-(R+d)^2}^{T-\ell}
 \eta^m\partial_s(W_\ell^m)\,ds
 &=\left[\frac{(\eta W_\ell)^m}{m}\right]_{s=T-\ell}
 -\int_{-(R+d)^2}^{T-\ell}
 \eta^{m-1}\eta_s W_\ell^m\,ds\\
 &\geq-\int_{-(R+d)^2}^{T-\ell}
 \eta^{m-1}|\eta_s|W_\ell^m\,ds.
\end{align*}
Integrating \eqref{eq:ptest1} over $0<\ell<h$ and $-(R+d)^2<s<T-\ell$, and using Fubini's theorem and the above inequality, we obtain
\begin{align*}
 &(m-1)\int_0^h\int_{-(R+d)^2}^{T-\ell}
 \int_{B_{R+d}}\eta^m W_\ell^{m-2}E_\ell\,dx\,ds\,d\ell\\
 &\quad\leq
 \int_0^h\int_{-(R+d)^2}^{T-\ell}
 \int_{B_{R+d}}\eta^{m-1}|\eta_s|W_\ell^m\,dx\,ds\,d\ell\\
 &\qquad+m\int_0^h\int_{-(R+d)^2}^{T-\ell}
 \int_{B_{R+d}}(\eta W_\ell)^{m-1}|D\eta||F_\ell|
 \,dx\,ds\,d\ell.
\end{align*}
By Fubini's theorem and the change of variables $t=s+\ell$,
we rewrite the above integrals over
$\mathcal D\cap\{t<T\}$, with
\[
 W_\ell=W(t,s),\qquad F_\ell=F(t,s),\qquad
 E_\ell=E(t,s).
\]
Since $E\geq0$, letting $T\uparrow0$ and applying the
monotone convergence theorem, we obtain
\begin{equation}\label{eq:penergy0}
 (m-1)\mathcal E_m
 \leq\int_{\mathcal D}\eta^{m-1}|\eta_s|W^m
 +m\int_{\mathcal D}(\eta W)^{m-1}|D\eta||F|.
\end{equation}
Using $0\leq W\leq3$, $0\leq\eta\leq1$, $|\eta_s|\leq C/d^2$, $q\leq2$ and $0<h<1$, we obtain
\begin{equation}\label{eq:ptimecutoff}
 \eta^{m-1}|\eta_s|W^m
 =(\eta W)^{m-2}\eta|\eta_s|W^2
 \leq Cd^{-2}(\eta W)^{m-2}
 \leq C\frac{h^{q-2}}{d^2}(\eta W)^{m-2}.
\end{equation}
For the second term on the right-hand side of
\eqref{eq:penergy0}, note that \eqref{eq:pflux1} yields
\[
 |F|\leq C(Mh)^{(2-q')/q'}E^{1/q'}
 =C(Mh)^{(q-2)/q}E^{1/q'}.
\]
To obtain a term that can be absorbed into the left-hand
side of \eqref{eq:penergy0}, we use the above estimate
and Young's inequality. For every $\eps>0$, we have
\begin{equation}\label{eq:pspacecutoff}
\begin{aligned}
 (\eta W)^{m-1}|D\eta||F|
 &\leq C(Mh)^{(q-2)/q}(\eta W)^{m-1}|D\eta|E^{1/q'}\\
 &=C\big(\eta^mW^{m-2}E\big)^{1/q'}
 \big((Mh)^{q-2}|D\eta|^q
 \eta^{2-q}W^q(\eta W)^{m-2}\big)^{1/q}\\
 &\leq \eps\eta^mW^{m-2}E
 +C_\eps(Mh)^{q-2}|D\eta|^q
 \eta^{2-q}W^q(\eta W)^{m-2}\\
 &\leq \eps\eta^mW^{m-2}E
 +C_\eps\frac{h^{q-2}}{d^2}(\eta W)^{m-2},
\end{aligned}
\end{equation}
where the last inequality follows from $0\leq\eta\leq1$, $0\leq W\leq3$ and
\[
 (Mh)^{q-2}|D\eta|^q
 \leq Ch^{q-2}d^{-q}
 \leq C\frac{h^{q-2}}{d^2},
\]
since $M\geq1$, $1<q\leq2$ and $0<d<1$.
Combining \eqref{eq:penergy0}, \eqref{eq:ptimecutoff} and \eqref{eq:pspacecutoff}, we obtain
\[
 (m-1-m\eps)\mathcal E_m
 \leq (C+mC_\eps)\frac{h^{q-2}}{d^2}I_{m-2}.
\]
Choosing $\eps=(m-1)/(2m)$ yields \eqref{eq:penergy}.

\smallskip
\noindent\textit{Claim 2 (Estimate for $I_m$).} We have
\begin{equation}\label{eq:pIm}
 I_m\leq C_m h\left(
 \mathcal E_m+\frac{h^{q-2}}{d^2}I_{m-2}\right).
\end{equation}
We consider the region
\[
 \mathcal T:=\{(x,s,\tau,t):(x,s,t)\in\mathcal D,\
 s<\tau<t\}
\]
and define
\[
 \begin{aligned}
 Z(x,t,\tau,s)
 :=\min\{W(x,t,s),W(x,\tau,s)\}
 =\big(\min\{v(x,t),v(x,\tau)\}-v(x,s)\big)_+.
 \end{aligned}
\]
We omit the arguments of $Z$ whenever convenient.
For fixed $s,\tau,t$, the function $Z$ is Lipschitz
continuous in space, and hence
$\eta^m Z^{m-1}\in W^{1,2}_0(B_{R+d})$.
Taking $\phi=\eta^m Z^{m-1}$ in \eqref{eq:pweakdiff}
with $\tau$ in place of $t$, we obtain
\begin{equation}\label{eq:ptest2}
 \int_{B_{R+d}}\eta^m Z^{m-1}
 \big(v_t(\tau)-v_t(s)\big)\,dx
 =-\int_{B_{R+d}}F(\tau,s)\cdot
 D(\eta^m Z^{m-1})\,dx
\end{equation}
for almost every $(s,\tau,t)$.

To recover $I_m$ from \eqref{eq:ptest2}, we integrate the two terms on the left-hand side in $\tau$ and $s$,
respectively. As in the proof of Claim~1, we first restrict the integrations to $t<T<0$.
For fixed $(x,s,t)\in\mathcal D$ with $t<T$, we write $W=W(x,t,s)$ and define
\[
 \Psi(r):=\int_0^r\min\{W,\xi_+\}^{m-1}\,d\xi.
\]
By the definition of $Z$ and the chain rule, we have
\begin{equation}\label{eq:ptauintegral}
 \int_s^t Z^{m-1}v_t(\tau)\,d\tau
 =\int_s^t\partial_\tau
 \big(\Psi(v(\tau)-v(s))\big)\,d\tau
 =\Psi(v(t)-v(s))
 =\Psi(W)=\frac{W^m}{m},
\end{equation}
where we used that $\Psi(r)=0$ for $r\leq0$.

On the other hand, for fixed $(x,\tau,t)$, the conditions $s>-(R+d)^2$, $t<s+h$ and $s<\tau$ imply that the range of $s$ in $\mathcal T$ is $(s_*,\tau)$, where
\[
 s_*:=\max\{-(R+d)^2,t-h\},
\]
provided that $s_*<\tau$.
For almost every $x$, the definition of $Z$ and the chain rule give
\[
 -Z^{m-1}v_t(s)=\frac1m\partial_s(Z^m)
 \qquad\text{for a.e. }s\in(s_*,\tau).
\]
At the upper endpoint $s=\tau$, we have $Z\leq W(\tau,\tau)=0$.
At the lower endpoint $s=s_*$, we have
\[
 \begin{cases}
 \eta=0 & \text{if }s_*=-(R+d)^2,\\
 Z\leq W(t,t-h)=0 & \text{if }s_*=t-h,
 \end{cases}
\]
where we used the choice of $\eta$ and the fact that $W(t,s)=0$ for $t-s\geq h$.
Hence $\eta Z=0$ at $s=s_*$ and $s=\tau$.
Integrating by parts in $s$, we obtain
\begin{equation}\label{eq:psintegral}
\begin{aligned}
 -\int_{s_*}^{\tau}\eta^m Z^{m-1}v_t(s)\,ds
 &=\frac1m\int_{s_*}^{\tau}
 \eta^m\partial_s(Z^m)\,ds\\
 &=\left[\frac{(\eta Z)^m}{m}\right]_{s=s_*}^{s=\tau}
 -\int_{s_*}^{\tau}\eta^{m-1}\eta_s Z^m\,ds\\
 &=-\int_{s_*}^{\tau}\eta^{m-1}\eta_s Z^m\,ds.
\end{aligned}
\end{equation}

Integrating \eqref{eq:ptest2} with respect to $s,\tau,t$ over the region $-(R+d)^2<s<\tau<t<\min\{s+h,T\}$, we obtain
\begin{equation}\label{eq:pinter0}
 \int_{\mathcal T\cap\{t<T\}}
 \eta^m Z^{m-1}\big(v_t(\tau)-v_t(s)\big)
 =-\int_{\mathcal T\cap\{t<T\}}
 F(\tau,s)\cdot D(\eta^m Z^{m-1}).
\end{equation}
By Fubini's theorem and \eqref{eq:ptauintegral}, we have
\begin{align*}
 &\int_{\mathcal T\cap\{t<T\}}\eta^m Z^{m-1}v_t(\tau)\\
 &\quad=\int_{B_{R+d}}\int_{-(R+d)^2}^{T}
 \int_s^{\min\{s+h,T\}}\eta^m
 \left(\int_s^t Z^{m-1}v_t(\tau)\,d\tau\right)
 \,dt\,ds\,dx\\
 &\quad=\frac1m\int_{B_{R+d}}\int_{-(R+d)^2}^{T}
 \int_s^{\min\{s+h,T\}}(\eta W)^m\,dt\,ds\,dx
 =\frac1m\int_{\mathcal D\cap\{t<T\}}(\eta W)^m.
\end{align*}
Similarly, changing the order of integration by Fubini's
theorem and using \eqref{eq:psintegral}, we obtain
\begin{align*}
 &-\int_{\mathcal T\cap\{t<T\}}\eta^m Z^{m-1}v_t(s)\\
 &\quad=-\int_{B_{R+d}}\int_{-(R+d)^2}^{T}
 \int_{s_*}^{t}
 \left(\int_{s_*}^{\tau}
 \eta^m Z^{m-1}v_t(s)\,ds\right)
 \,d\tau\,dt\,dx\\
 &\quad=-\int_{B_{R+d}}\int_{-(R+d)^2}^{T}
 \int_{s_*}^{t}\int_{s_*}^{\tau}
 \eta^{m-1}\eta_s Z^m\,ds\,d\tau\,dt\,dx
 =-\int_{\mathcal T\cap\{t<T\}}\eta^{m-1}\eta_s Z^m.
\end{align*}
Substituting these identities into \eqref{eq:pinter0},
we obtain
\begin{equation}\label{eq:pinter}
 \frac1m\int_{\mathcal D\cap\{t<T\}}(\eta W)^m
 =
 \int_{\mathcal T\cap\{t<T\}}
 \left(\eta^{m-1}\eta_s Z^m
 -F(\tau,s)\cdot D(\eta^m Z^{m-1})\right).
\end{equation}

We estimate the terms on the right-hand side of
\eqref{eq:pinter}.
For the spatial term on the right-hand side of
\eqref{eq:pinter}, we have
\begin{equation}\label{eq:pspatialexpand}
 -F(\tau,s)\cdot D(\eta^m Z^{m-1})
 =-(m-1)\eta^m Z^{m-2}F(\tau,s)\cdot DZ
 -m(\eta Z)^{m-1}F(\tau,s)\cdot D\eta.
\end{equation}
Writing $Z=W(\tau,s)-(W(\tau,s)-W(t,s))_+$
and applying the chain rule, we have
\[
 -F(\tau,s)\cdot DZ=
 \begin{cases}
 -E(\tau,s) & \text{if }0<W(\tau,s)\leq W(t,s),\\
 -F(\tau,s)\cdot\big(Dv(t)-Dv(s)\big)
 & \text{if }0<W(t,s)<W(\tau,s),\\
 0 & \text{if }Z=0
 \end{cases}
 \qquad\text{a.e.}
\]
Using \eqref{eq:pflux2}, $E\geq0$ and
$Z\leq W(t,s),W(\tau,s)$, we obtain
\begin{equation}\label{eq:pmixed}
 -Z^{m-2}F(\tau,s)\cdot DZ
 \leq C\big(
 W(\tau,s)^{m-2}E(\tau,s)
 +W(t,s)^{m-2}E(t,s)\big).
\end{equation}
For the term involving $\eta_s$ in \eqref{eq:pinter}
and the term involving $D\eta$ in \eqref{eq:pspatialexpand},
we use $Z\leq W(\tau,s)$ and apply
\eqref{eq:ptimecutoff} and \eqref{eq:pspacecutoff}
with $(\tau,s)$ in place of $(t,s)$ and $\eps=1$.
This gives
\begin{equation}\label{eq:pZcutoff}
\begin{aligned}
 \eta^{m-1}|\eta_s|Z^m
 &\leq\eta^{m-1}|\eta_s|W(\tau,s)^m
 \leq C\frac{h^{q-2}}{d^2}(\eta W(\tau,s))^{m-2},\\
 (\eta Z)^{m-1}|D\eta||F(\tau,s)|
 &\leq(\eta W(\tau,s))^{m-1}|D\eta||F(\tau,s)|\\
 &\leq\eta^m W(\tau,s)^{m-2}E(\tau,s)
 +C\frac{h^{q-2}}{d^2}(\eta W(\tau,s))^{m-2}.
\end{aligned}
\end{equation}
Combining \eqref{eq:pinter}, \eqref{eq:pspatialexpand},
\eqref{eq:pmixed} and \eqref{eq:pZcutoff}, we obtain
\begin{equation}\label{eq:pIm0}
\begin{aligned}
 \int_{\mathcal D\cap\{t<T\}}(\eta W)^m
 &\leq C_m\int_{\mathcal T}
 \eta^m\big(
 W(\tau,s)^{m-2}E(\tau,s)
 +W(t,s)^{m-2}E(t,s)\big)\\
 &\quad+C_m\frac{h^{q-2}}{d^2}
 \int_{\mathcal T}(\eta W(\tau,s))^{m-2},
\end{aligned}
\end{equation}
where we enlarged the integration region to $\mathcal T$ using the nonnegativity of the integrands.

We set
\[
 H_1:=\eta^m W^{m-2}E,\qquad
 H_2:=(\eta W)^{m-2}
 \quad\text{on }\mathcal D.
\]
By Fubini's theorem, we have
\begin{align*}
 \int_{\mathcal T}H_1(x,s,t)
 &=\int_{\mathcal D}(t-s)H_1(x,s,t)
 \leq h\int_{\mathcal D}H_1,\\
 \int_{\mathcal T}H_i(x,s,\tau)
 &=\int_{B_{R+d}}\int_{-(R+d)^2}^0
 \int_s^{\min\{s+h,0\}}
 \int_\tau^{\min\{s+h,0\}}
 H_i(x,s,\tau)\,dt\,d\tau\,ds\,dx\\
 &=\int_{\mathcal D}
 \big(\min\{s+h,0\}-t\big)H_i(x,s,t)
 \leq h\int_{\mathcal D}H_i
 \qquad\text{for }i=1,2.
\end{align*}
Consequently, it follows from \eqref{eq:pIm0} that
\begin{align*}
 \int_{\mathcal D\cap\{t<T\}}(\eta W)^m
 \leq C_m h\left(
 \int_{\mathcal D}H_1
 +\frac{h^{q-2}}{d^2}\int_{\mathcal D}H_2\right)
 =C_m h\left(
 \mathcal E_m+\frac{h^{q-2}}{d^2}I_{m-2}\right).
\end{align*}
Letting $T\uparrow0$ and applying the monotone convergence
theorem, we obtain \eqref{eq:pIm}.

\smallskip
Combining \eqref{eq:penergy} and \eqref{eq:pIm},
and applying H\"older's inequality, we obtain
\begin{equation}\label{eq:pmomentrec}
 I_m\leq C_m\frac{h^{q-1}}{d^2}I_{m-2}
 \leq C_m\frac{h^{q-1}}{d^2}
 I_m^{(m-2)/m}|\mathcal D|^{2/m}.
\end{equation}
Since $|\mathcal D|\leq h|Q_{R+d}|\leq C$,
it follows from \eqref{eq:pmomentrec} that
\[
 I_m^{2/m}
 \leq C_m\frac{h^{q-1}}{d^2}|\mathcal D|^{2/m}
 \leq C_m\frac{h^{q-1}}{d^2}
 \qquad\text{for }I_m>0.
\]
Finally, since $\eta=1$ on $Q_{R+d/2}$ and
$\mathcal D_{R+d/2}\subset\mathcal D$, we have
\[
 \norm{W}_{L^m(\mathcal D_{R+d/2})}
 \leq I_m^{1/m}
 \leq C_m\frac{h^{(q-1)/2}}{d},
\]
which proves \eqref{eq:pmoment}.
\end{proof}

\subsection{A pointwise estimate for time increments}

We now use the $L^m$ estimate in Lemma~\ref{lem:pmoment}
to obtain a pointwise estimate for $W$ and complete
the proof of Theorem~\ref{thm:ptime}.
\begin{proof}[Proof of Theorem~\ref{thm:ptime}]
To establish \eqref{rec} with $\theta=1$, we take
$d=h^\nu$, where $\nu=(q-1)/8$.
We first show that, for all sufficiently small $h>0$
and $1/2\leq R<R+d\leq3/4$,
\begin{equation}\label{eq:ppointwise}
 W(x,t,s)\leq d
\end{equation}
for all $(x,t),(x,s)\in\ov Q_R$ with $h/2\leq t-s<h$.

To prove \eqref{eq:ppointwise}, choose an integer
$m\geq3$ such that
\[
 \nu m\geq(1+\nu)(n+4),
\]
and consider the set
\[
 S_d:=\{(x,s,t)\in\mathcal D_{R+d/2}:
 W(x,t,s)>d/2\}.
\]
By Chebyshev's inequality and \eqref{eq:pmoment},
we have
\begin{equation}\label{eq:pupper}
 |S_d|
 \leq\left(\frac2d\right)^m
 \int_{\mathcal D_{R+d/2}}W^m
 \leq\left(\frac{2C_mh^{(q-1)/2}}{d^2}\right)^m
 =(2C_m)^m d^{2m},
\end{equation}
where we used $h^{(q-1)/2}=d^4$. 

Suppose, to the contrary, that there exist $(x,t),(x,s)\in\ov Q_R$ with $h/2\leq t-s<h$ such that $W(x,t,s)>d$.
To obtain a lower bound for $|S_d|$, we construct a subset of $S_d$ near $(x,s,t)$.
With $G$ as in Lemma~\ref{lem:pmod}, we set
\[
 \rho:=\frac{dh}{8G},\qquad
 \mathcal P:=B_\rho(x)\times(s,s+\rho^2)
 \times(t-\rho^2,t).
\]
Since $\rho<d/2$, we have $B_\rho(x)\subset B_{R+d/2}$.
Moreover, for every $(y,s',t')\in\mathcal P$,
\[
 0<h/2-2\rho^2
 \leq t-s-2\rho^2<t'-s'<t-s<h.
\]
Hence $\mathcal P\subset\mathcal D_{R+d/2}$.
For every $(y,s',t')\in\mathcal P$, it follows from \eqref{eq:pmod} that
\[
 |u(y,t')-u(x,t)|, |u(y,s')-u(x,s)|\leq2G\rho.
\]
Hence, by \eqref{eq:pW} and $t'-s'<t-s$, we have
\begin{align*}
 MhW(y,t',s')
 &\geq u(y,t')-u(y,s')-M(t'-s')\\
 &\geq u(x,t)-u(x,s)-M(t-s)-4G\rho\\
 &=MhW(x,t,s)-4G\rho>Mhd-4G\rho
 \geq\frac12 Mhd,
\end{align*}
where the last inequality follows from $M\geq1$ and
the choice of $\rho$.
Thus $W(y,t',s')>d/2$, which implies
$\mathcal P\subset S_d$.
By the choice of $m$, we have
\begin{equation}\label{eq:plower}
 |S_d|\geq|\mathcal P|
 =|B_1|\rho^{n+4}
 =ch^{(1+\nu)(n+4)}\geq cd^m.
\end{equation}
Combining \eqref{eq:pupper} and \eqref{eq:plower} yields a contradiction for sufficiently small $h>0$, uniformly in $R$, proving \eqref{eq:ppointwise}.

Applying \eqref{eq:ppointwise} to both $u$ and $-u$ with the same $M$, we obtain \eqref{rec} with $\theta=1$,
as in the proof of Proposition~\ref{drop}.
Repeating the iteration argument in the proof of
Lemma~\ref{iterate}, we obtain
\[
 \sup_{0<h<1/32}K_{1/2}(h)\leq C.
\]
The desired Lipschitz estimate follows from \eqref{Kdef},
and hence we obtain the estimate for the weak time derivative.
\end{proof}

\section{Gradient estimates for the homogeneous equation}\label{sec7}

To prove Theorem~\ref{gradthm}, we follow the approach of \cite[Theorem~1.3]{LLYZ25} and use the time Lipschitz estimate
in Theorem~\ref{thm1} to apply elliptic regularity theory on each time slice.
Since the iteration in Section~\ref{sec8} involves subtracting affine functions, we first establish estimates for the shifted equation \eqref{shift} with $g=0$ that are uniform in $p$ and $\nu$.

Let $G_0\geq1$ denote the Lipschitz constant in Lemma~\ref{shiftlip}, and set $\nu_*=(2+2G_0)^{-1}$.
If $|p|+\nu=1$ and $\nu\leq\nu_*$, then
\begin{equation}\label{sep}
 \frac12\leq 1-\nu(1+G_0)\leq |p+\nu q|
 \leq 1+\nu G_0\leq2
 \qquad\text{for all } |q|\leq G_0.
\end{equation}
Therefore, \eqref{shift} reduces to a uniformly parabolic equation when $\nu \leq \nu_*$.

\begin{prop}\label{shiftedgrad} 
Let $w$ be a viscosity solution to \eqref{shift} in $Q_1$ with $g=0$,
$|p|+\nu=1$ and $\norm{w}_{L^\infty(Q_1)}\leq1$.
Then for every $\alpha$ as in \eqref{allowed}, we have
\[
 \sup_{x\in B_{1/4}}[w(x,\cdot)]_{\Lip([-1/16,0])}
 +\sup_{-1/64\leq t\leq0}[Dw(\cdot,t)]_{C^\alpha(B_{1/8})}
 \leq C,
\]
where $C>0$ depends only on $n,\lambda,\Lambda,\gamma$ and $\alpha$.
\end{prop}

\begin{proof}
We first prove the Lipschitz estimate in time.
If $\nu\geq\nu_*$, then $V(x,t):=\nu w(x,t)+p\cdot x$ solves
\eqref{unshift} with $g=0$ and $\norm{V}_{L^\infty(Q_1)}\leq1$.
Theorem~\ref{thm1} therefore gives
\[
 |w(x,t)-w(x,s)|=\frac1\nu|V(x,t)-V(x,s)|
 \leq\frac{C}{\nu_*}|t-s|
 \qquad\text{for all }(x,t),(x,s)\in Q_{1/2}.
\]
If $\nu<\nu_*$, Lemma~\ref{shiftlip} and \eqref{sep} give
$1/2\leq|p+\nu q|\leq2$ for every test gradient $q$ of $w$
in $Q_{1/2}$.
By Remark~\ref{truncation}, $w$ satisfies \eqref{boundedcoeff} in $Q_{1/2}$ with $F$ replaced by $H$
and $L=L(\gamma)$.
The desired time estimate in $Q_{1/4}$ now follows from
Proposition~\ref{regular} by scaling.

For the spatial estimate, set $\theta=1/\alpha-1$ and note that
$\theta>0$ and $\theta\geq\gamma$ by \eqref{allowed}.
Define
\[
 z:=
 \begin{cases}
 V/\nu=w+(p/\nu)\cdot x & \text{if }\nu\geq\nu_*,\\
 w & \text{if }\nu<\nu_*.
 \end{cases}
\]
Then $z$ satisfies
\[
 \begin{cases}
 z_t=\nu^\gamma|Dz|^\gamma H(D^2z)
 & \text{if }\nu\geq\nu_*,\\
 a(Dz)z_t=H(D^2z)
 & \text{if }\nu<\nu_*,
 \end{cases}
\]
in the viscosity sense in $Q_{1/2}$.
Moreover, $z$ is uniformly bounded and, by Lemma~\ref{shiftlip} and the preceding time Lipschitz estimate, is uniformly Lipschitz continuous in space and time in $Q_{1/4}$.
We claim that for every $t\in[-1/64,0)$, $z(\cdot,t)$ satisfies
\[
 -C\leq |Dz|^\theta H(D^2z)\leq C
 \qquad\text{in }B_{1/4}
\]
in the viscosity sense.
Fix $t\in[-1/64,0)$ and let $\phi\in C^2(B_{1/4})$ touch $z(\cdot,t)$ strictly from above at $x_0\in B_{1/4}$.
For $\eps>0$, maximize
\[
 z(x,s)-\phi(x)-\frac{(s-t)^2}{2\eps}
\]
over $(x,s)$ in a sufficiently small closed neighborhood of $(x_0,t)$ contained in $B_{1/4}\times(-1/16,0)$.
Let $(x_\eps,s_\eps)$ be a maximum point.
Then $(x_\eps,s_\eps)\to(x_0,t)$ as $\eps\to0$.
Set $q=D\phi(x_\eps)$ and $\tau=(s_\eps-t)/\eps$.
The Lipschitz bounds give $|q|+|\tau|\leq C$.
For $q\ne0$, the viscosity subsolution inequalities for $z$ yield
\[
 |q|^\theta H(D^2\phi(x_\eps))\geq
 \begin{cases}
  \nu^{-\gamma}|q|^{\theta-\gamma}\tau & \text{if }\nu\geq\nu_*\\
  |q|^\theta a(q)\tau & \text{if }\nu<\nu_*
 \end{cases}
 \geq -C.
\]
For $q=0$, the left-hand side vanishes since $\theta>0$.
Letting $\eps\to0$ and arguing similarly at lower contacts proves the claim.

Since $\alpha=1/(1+\theta)<\alpha_F$, the proof of \cite[Theorem~3.1]{ART15} applies to the above viscosity inequalities and yields
\[
 [Dw(\cdot,t)]_{C^\alpha(B_{1/8})}
 =[Dz(\cdot,t)]_{C^\alpha(B_{1/8})}\leq C.
\]
The estimate extends to $t=0$ by the uniform spatial $C^{1,\alpha}$ bound and the Arzel\`a--Ascoli theorem.
\end{proof}

\begin{proof}[Proof of Theorem~\ref{gradthm}] 
Lemma~\ref{spatial} and Proposition~\ref{shiftedgrad} with
$(p,\nu)=(0,1)$ yield uniform $C^{1,\alpha}$ estimates in space
and Lipschitz estimates in time for $u$ in $Q_{3/4}$.
The desired time estimate for $Du$ in $Q_{1/2}$ follows from
Lemma~\ref{interp} with $\beta=1$.
\end{proof}

\section{Spatial gradient estimates for the inhomogeneous equation}\label{sec8}

By Proposition~\ref{badsource}, the Lipschitz estimate in time used in
Section~\ref{sec7} may fail for \eqref{forced}.
At each scale we therefore compare the given solution with that of
the corresponding homogeneous problem.

\begin{lem}\label{replace}
Let $w\in C(\ov Q)$ be a viscosity solution to \eqref{shift} in
$Q=B_R\times(a,b]$.
Let $v\in C(\ov Q)$ be a viscosity solution of the Dirichlet problem
\[
 \begin{cases}
  v_t=|p+\nu Dv|^\gamma H(D^2v) & \text{in } Q,\\
  v=w & \text{on } \partial_p Q.
 \end{cases}
\]
Then
\begin{equation}\label{replacement}
 \norm{v}_{L^\infty(Q)}\leq\norm{w}_{L^\infty(Q)},\qquad
 |w(x,t)-v(x,t)|\leq(t-a)\norm{g}_{L^\infty(Q)}
 \quad\text{in }Q.
\end{equation}
\end{lem}
\begin{proof}
In view of \eqref{unshift}, the existence of $v$ follows from Perron's
method (see \cite[Section~4]{CIL1992} and \cite[Section~4]{Dem11}).
By the comparison principle (see \cite[Theorem~1]{Dem11} and
\cite[Theorem~2.9]{Yun25}), $v$ lies between the constants
$\pm\norm{w}_{L^\infty(Q)}$.
The second estimate in \eqref{replacement} follows by comparing $v$
with the subsolution $w-(t-a)\norm{g}_{L^\infty(Q)}$ and the
supersolution $w+(t-a)\norm{g}_{L^\infty(Q)}$ of the homogeneous equation.
\end{proof}

We now adapt the affine approximation argument of \cite{ART15,IS13}.
At each step, we choose an intrinsic time scale depending on the slope of the approximating affine function so that
the rescaled equation takes the form \eqref{shift} with $|p|+\nu=1$.
This allows us to apply Proposition~\ref{shiftedgrad} to the corresponding homogeneous problem.

\begin{prop}\label{firstmod} 
Let $u$ and $\alpha$ be as in Theorem~\ref{forcedthm}.
Then for every $0<R<1$, we have
\begin{align}
 \sup_{-R^2<t\leq0}\norm{Du(\cdot,t)}_{C^\alpha(B_R)}&\leq C,\label{spforced}\\
 |u(x,t)-u(x,s)|
 &\leq
 \begin{cases}
  C|t-s|^{\frac{1+\alpha}{2}},
  & \gamma>0,\\[4pt]
  C|t-s|^{\frac{1+\alpha}{2-\alpha\gamma}},
  & -1<\gamma\leq0,
 \end{cases} \text{ for all }(x,t),(x,s)\in Q_R, \label{preforce}
\end{align}
where $C$ depends on the same quantities as in Theorem~\ref{forcedthm}
and on $R$.
\end{prop}

\begin{proof}
Fix $\alpha<\beta<\min\{\alpha_F,1/(1+\gamma)\}$.
We choose $\rho\in(0,1/8)$ and $\eps>0$ below.
For $(x_0,t_0)\in Q_R$, apply the scaling in \eqref{scale} to $u-u(x_0,t_0)$ with $A=1+2\norm{u}_\infty$ and $r>0$ sufficiently small.
The rescaled solution $w\in C(\ov Q_1)$ satisfies \eqref{shift} with $(p,\nu)=(0,1)$, $H=F_{r,A}$ and
\[
 w(0,0)=0,\qquad \norm{w}_\infty\leq1,\qquad
 \norm{g}_\infty\leq\frac{r^{2+\gamma}}{A^{1+\gamma}}\norm{f}_\infty\leq\eps.
\]

For a sequence $\{b_j\}\subset\R^n$, set
\begin{equation}\label{induced}
 r_j=\rho^j,\qquad B_j=|b_j|+r_j^\alpha,\qquad T_j=r_j^2B_j^{-\gamma}.
\end{equation}
Starting with $b_0=0$, we construct $b_j$ inductively so that
\begin{equation}\label{tubeest}
 \sup_{B_{r_j}\times[-T_j,0]}|w-b_j\cdot x|\leq r_j^{1+\alpha},
 \qquad |b_{j+1}-b_j|\leq G_0r_j^\alpha.
\end{equation}
The first estimate holds for $j=0$.
Suppose it holds at step $j$ and the second holds at all preceding steps.
Then
\[
 r_j^\alpha\leq B_j\leq1+\frac{G_0}{1-\rho^\alpha}\leq C.
\]
Consequently, by \eqref{induced},
\begin{equation}\label{timescale}
 \begin{cases}
  cr_j^2\leq T_j\leq r_j^{2-\alpha\gamma},
  & \gamma>0,\\[4pt]
  r_j^{2-\alpha\gamma}\leq T_j\leq Cr_j^2,
  & -1<\gamma\leq0.
 \end{cases}
\end{equation}
In particular, $T_j\leq Cr_j^{1+\beta}$ in both cases since $1+\beta<\min\{2,2-\alpha\gamma\}$.
Define
\begin{equation}\label{renorm}
 w_j(x,t)=\frac{w(r_jx,T_jt)-r_j b_j\cdot x}{r_j^{1+\alpha}},
 \qquad p_j=\frac{b_j}{B_j},\qquad \nu_j=\frac{r_j^\alpha}{B_j}.
\end{equation}
Then $\norm{w_j}_\infty\leq1$ and $|p_j|+\nu_j=1$.
Since $\nu_jw_j+p_j\cdot x=w(r_jx,T_jt)/(r_jB_j)$, it follows from \eqref{scale} and \eqref{unshift} that $w_j$ solves \eqref{shift} in $Q_1$ with $(p,\nu)=(p_j,\nu_j)$, $H_j(X)=r_j^{1-\alpha}H(r_j^{\alpha-1}X)$ and
\[
 g_j(x,t)=\frac{T_j}{r_j^{1+\alpha}}g(r_jx,T_jt),\qquad
 \norm{g_j}_\infty
 \leq\frac{T_j}{r_j^{1+\alpha}}\eps
 \leq C\eps r_j^{\beta-\alpha}
 \leq C\eps\leq1
\]
for $\eps$ sufficiently small.

Let $v_j$ be the solution of the corresponding homogeneous problem in $Q_1$ with boundary values $w_j$ on $\partial_pQ_1$.
Since $w_j(0,0)=0$, Lemma~\ref{replace} gives $\norm{v_j}_\infty\leq1$ and $|v_j(0,0)|\leq\norm{v_j-w_j}_\infty\leq\norm{g_j}_\infty$.
Applying the Lipschitz estimate in time and the spatial $C^{1,\beta}$ estimate at $t=0$ in Proposition~\ref{shiftedgrad} to $v_j$, we obtain
\[
 |w_j(x,t)-Dv_j(0,0)\cdot x|
 \leq2\norm{g_j}_\infty+C_\beta(|x|^{1+\beta}+|t|)
 \quad\text{in }B_{1/8}\times[-1/16,0].
\]
Set $b_{j+1}=b_j+r_j^\alpha Dv_j(0,0)$.
Since $|Dv_j(0,0)|\leq G_0$ by Lemma~\ref{shiftlip}, we obtain the second estimate in \eqref{tubeest} and
\begin{equation}\label{ratios}
 \frac{\rho^\alpha}{1+G_0}
 \leq\frac{B_{j+1}}{B_j}\leq1+G_0,
 \qquad
 c_\rho\leq\frac{T_{j+1}}{T_j}
 \leq C_*\rho^{1+\beta},
\end{equation}
where $c_\rho>0$ is independent of $j$ and $C_*=(1+G_0)^{|\gamma|}$.
Indeed, since $1+\beta<\min\{2,2-\alpha\gamma\}$,
\[
 \frac{T_{j+1}}{T_j}
 =\rho^2\left(\frac{B_{j+1}}{B_j}\right)^{-\gamma}
 \leq C_*\max\{\rho^2,\rho^{2-\alpha\gamma}\}
 \leq C_*\rho^{1+\beta}.
\]
Since $\beta>\alpha$, we can choose $\rho$ and then $\eps$ so that $C_*\rho^{1+\beta}\leq1/16$ and
\[
 \begin{aligned}
 \sup_{B_\rho\times[-T_{j+1}/T_j,0]}
 |w_j-Dv_j(0,0)\cdot x|
 &\leq2\norm{g_j}_\infty
 +C_{\beta}
 \left(\rho^{1+\beta}+\frac{T_{j+1}}{T_j}\right)\\
 &\leq C\eps+C\rho^{1+\beta}\leq\rho^{1+\alpha}.
 \end{aligned}
\]
Scaling back using \eqref{renorm}, we obtain the first estimate in \eqref{tubeest} at step $j+1$.

By \eqref{tubeest}, $b_j$ converges to some $b_\infty\in\R^n$ with $|b_j-b_\infty|\leq Cr_j^\alpha$.
Hence $|w(x,0)-b_\infty\cdot x|\leq C|x|^{1+\alpha}$ in $B_1$.
The estimate \eqref{spforced} now follows from the standard characterization of $C^{1,\alpha}$ functions by affine approximations.

Finally, $T_j\downarrow0$ by \eqref{ratios}.
For $0<h\leq1$, choose $j\geq0$ such that $T_{j+1}\leq h\leq T_j$.
By \eqref{timescale},
\[
 h\geq T_{j+1}\geq
 \begin{cases}
  cr_j^2, & \gamma>0,\\[3pt]
  cr_j^{2-\alpha\gamma}, & -1<\gamma\leq0,
 \end{cases}
\]
for some $c>0$.
It follows from \eqref{tubeest} that
\[
 |w(0,-h)|
 \leq r_j^{1+\alpha}
 \leq
 \begin{cases}
  Ch^{\frac{1+\alpha}{2}},
  & \gamma>0,\\[4pt]
  Ch^{\frac{1+\alpha}{2-\alpha\gamma}},
  & -1<\gamma\leq0.
 \end{cases}
\]
Scaling back yields \eqref{preforce}.
\end{proof}

\section{Time regularity for the inhomogeneous equation}\label{sec9}

For $\gamma\leq0$, \eqref{preforce} gives the desired time estimate.
For $\gamma>0$, the time scale $T_j$ in \eqref{induced} may be much smaller than $r_j^{2-\alpha\gamma}$.
Indeed, by \eqref{induced} and \eqref{renorm},
\begin{equation}\label{intrinsictime}
 T_j=r_j^{2-\alpha\gamma}\nu_j^\gamma.
\end{equation}
Thus, this can occur only when $\nu_j$ is small, in which case the rescaled equation is uniformly parabolic by \eqref{sep} and Lemma~\ref{shiftlip}.
We therefore first improve the time regularity for solutions whose spatial gradients are bounded away from zero.

\begin{prop}\label{almostlip} 
Let $\gamma>0$ and let $v$ be a viscosity solution to \eqref{forced} in $Q_1$ such that
\[
 \norm{v}_{L^\infty(Q_1)}+\norm{f}_{L^\infty(Q_1)}\leq C_0,\qquad
 0<m_0\leq |Dv|\leq G\quad\text{in }Q_1.
\]
Then for every $\delta\in(0,1)$, we have
\[
 |v(x,t)-v(x,s)|\leq C|t-s|^\delta
 \qquad\text{for all }(x,t),(x,s)\in Q_{1/2},
\]
where $C=C(n,\lambda,\Lambda,\gamma,C_0,m_0,G,\delta)>0$.
\end{prop}
\begin{proof}
Let $Q_r(x,t)\subset Q_{3/4}$ and set $p=Dv(x,t)$.
Let $U$ solve the corresponding homogeneous problem in $Q_r(x,t)$ with boundary values $v$ on $\partial_pQ_r(x,t)$.
By \eqref{replacement} and Proposition~\ref{firstmod}, there exists $\alpha>0$ such that
\[
 \norm{U-v}_\infty\leq C_0r^2,\qquad
 \sup_{(y,s)\in Q_r(x,t)}|U(y,s)-v(x,t)-p\cdot(y-x)|\leq Cr^{1+\alpha}.
\]
Choose $c\in(0,1/4)$ so that $c^2m_0^{-\gamma}<1/4$.
Since $|p|\geq m_0$, we can take $r$ sufficiently small so that $Cr^{1+\alpha}\leq\eta cr|p|$, where $\eta$ is as in Corollary~\ref{close}.
Thus, Corollary~\ref{close} applies at every point of $Q_{r/2}(x,t)$ with radius $cr$.
Consequently, $U$ is uniformly Lipschitz in space and every test gradient $q$ of $U$ in $Q_{r/2}(x,t)$ satisfies $m_0/2\leq |q|\leq 3G/2$.
By Remark~\ref{truncation}, $U$ satisfies \eqref{boundedcoeff} in $Q_{r/2}(x,t)$.

We now improve the H\"older exponent in time by a bootstrap argument.
Suppose that $|\delta_hv|\leq Ch^\beta$ locally for some $\beta\in[0,1)$, starting with $\beta=0$.
Since $\norm{U-v(x,t)}_{L^\infty(Q_{r/2}(x,t))}\leq Cr$, we may apply Lemma~\ref{relative} to
$(2/r)(U-v(x,t))$ after rescaling $Q_{r/2}(x,t)$ to $Q_1$.
Scaling back, the H\"older estimate for $\delta_hU$ gives
\[
 |\delta_h^2U(x,t)|
 \leq C(h/r^2)^\theta
 \norm{\delta_hU}_{L^\infty(Q_{r/4}(x,t))}
 \leq C(h/r^2)^\theta(h^\beta+r^2)
\]
for $0<h<r^2/64$, where
$\delta_h^2U(x,t)=\delta_hU(x,t)-\delta_hU(x,t-h)$.
In the last inequality, we used $\norm{U-v}_\infty\leq C_0r^2$ and the assumption $|\delta_hv|\leq Ch^\beta$.
Consequently,
\[
 |\delta_h^2v(x,t)|
 \leq |\delta_h^2U(x,t)|+Cr^2
 \leq C\big((h/r^2)^\theta h^\beta+r^2\big).
\]
Balancing the two terms on the right-hand side, we choose $r^2=h^{\beta'}$ with $\beta'=(\beta+\theta)/(1+\theta)\in(\beta,1)$.
Since $\beta'<1$, there exists $h_0>0$ such that $h<r^2/64$ for all $0<h\leq h_0$.
Then for $0<h<h_0$,
\[
 |\delta_h^2v(x,t)|\leq Ch^{\beta'}.
\]
Iterating the identity
$2\delta_hv=\delta_{2h}v+\delta_h^2v$, we obtain
\[
 \delta_hv
 =2^{-m}\delta_{2^mh}v
 +\sum_{i=0}^{m-1}2^{-i-1}\delta_{2^ih}^2v.
\]
For $0<h\leq h_0$, choose $m\geq0$ such that
$h_0/2<2^mh\leq h_0$.
Since $2^{-m}\leq 2h/h_0$ and $\beta'<1$, we deduce that
\[
 |\delta_hv|
 \leq C2^{-m}
 +Ch^{\beta'}\sum_{i=0}^{m-1}2^{i(\beta'-1)}
 \leq Ch^{\beta'}
\]
on any smaller cylinder.
Since $1-\beta'=(1-\beta)/(1+\theta)$ and $\theta>0$ is fixed, finitely many iterations between $Q_{3/4}$ and $Q_{1/2}$ yield the desired estimate for every $\delta\in(0,1)$.
\end{proof}

We now apply Proposition~\ref{almostlip} at the first scale at which $\nu_j\leq\nu_*$, where $\nu_*$ is as in \eqref{sep}.

\begin{proof}[Proof of Theorem~\ref{forcedthm}]
By Proposition~\ref{firstmod} and Lemma~\ref{interp}, it suffices to prove the time estimate for $u$ when $\gamma>0$.
Let $\beta=(1+\alpha)/(2-\alpha\gamma)<1$ and use the notation of \eqref{induced}--\eqref{renorm}.

Let $j$ be the first index such that $\nu_j\leq\nu_*$, with $j=\infty$ if no such index exists.
For $i<j$ and $T_{i+1}\leq h\leq T_i$, it follows from \eqref{ratios} and \eqref{intrinsictime} that $h\geq T_{i+1} \geq cT_i\geq cr_i^{2-\alpha\gamma}$.
Thus, by \eqref{tubeest},
\[
 |w(0,0)-w(0,-h)|\leq r_i^{1+\alpha}\leq Ch^\beta.
\]
It remains to consider the case $j<\infty$ and $0<h<T_j$.
By the minimality of $j$ and \eqref{ratios},
\[
 \nu_*\geq\nu_j
 =\rho^\alpha\frac{B_{j-1}}{B_j}\nu_{j-1}
 \geq\frac{\rho^\alpha\nu_*}{1+G_0}.
\]
Consequently, by \eqref{renorm} and \eqref{intrinsictime},
\[
 B_j\approx r_j^\alpha,\qquad
 T_j\approx r_j^{2-\alpha\gamma}.
\]
By \eqref{unshift}, the function
\[
 V_j(x,t)=\nu_j w_j(x,t)+p_j\cdot x=\frac{w(r_jx,T_jt)}{r_jB_j}
\]
solves \eqref{forced} in $Q_1$ with $f$ replaced by $\nu_jg_j$.
Moreover, $\norm{V_j}_\infty\leq1$ and $\norm{\nu_jg_j}_\infty\leq1$.
By \eqref{spforced} and Lemma~\ref{shiftlip}, $Dw_j$ exists and $|Dw_j|\leq G_0$ in $Q_{1/2}$.
Thus $\tfrac12\leq |DV_j|\leq2$ in $Q_{1/2}$ by \eqref{sep}.

Applying Proposition~\ref{almostlip} with $\delta=\beta$ to $2V_j(x/2,t/4)$, we obtain, for $0<h<T_j/16$,
\[
 \begin{aligned}
 |w(0,0)-w(0,-h)|
 &=r_jB_j
 \left|V_j(0,0)-V_j\left(0,-h/T_j\right)\right|\\
 &\leq Cr_jB_j\left( h/T_j\right)^\beta\\
 &\leq Cr_j^{1+\alpha}
 \left( h/{r_j^{{2-\alpha\gamma}}}\right)^\beta
 =Ch^\beta.
 \end{aligned}
\]
For $T_j/16\leq h\leq T_j$, the same estimate follows from \eqref{tubeest} and $T_j\approx r_j^{{2-\alpha\gamma}}$, as in the case $i<j$.
Scaling back and applying Lemma~\ref{interp} locally, we obtain the time exponent $\alpha\beta/(1+\alpha)=\alpha/(2-\alpha\gamma)$ for $Du$.
\end{proof}

\begin{proof}[Proof of Corollary~\ref{strictrecovery}]
For $\gamma=0$, the time estimate for $u$ follows from \cite[Theorem~3.1]{CK15}.
For $\gamma>0$, it follows from Theorem~\ref{forcedthm}, since $(1+\alpha)/(2-\alpha\gamma)\to1$ as $\alpha\uparrow1/(1+\gamma).$
Choose an admissible spatial exponent $\bar\alpha>\alpha$ and then $\beta\in(0,1)$ sufficiently close to $1$ so that
\[
 \frac{\bar\alpha\beta}{1+\bar\alpha}>\frac{\alpha}{1+\alpha}.
\]
The desired estimate for $Du$ follows by applying Lemma~\ref{interp} locally with exponents $\bar\alpha$ and $\beta$.
\end{proof}

\section{Counterexamples for the inhomogeneous equation}\label{sec10}

To prove Proposition~\ref{badsource}, we first consider \eqref{forced}
with $n=1$ and $F(X)=X$.
For a function $V=V(y,t)$, set
\begin{equation}\label{cuspchange}
 q:=\frac{1}{1+\gamma},\qquad
 y:=\frac{|x|^{1+q}}{1+q},\qquad
 U(x,t):=V(y,t).
\end{equation}
Since $q(1+\gamma)=1$, we have
\begin{equation}\label{cuspidentity}
 U_x=\operatorname{sgn}(x)|x|^q V_y,\qquad
 |U_x|^\gamma U_{xx}
 =V_y^\gamma\big(qV_y+(1+q)yV_{yy}\big)
\end{equation}
whenever $x\ne0$ and $V_y>0$.

We first consider a solution of \eqref{eq} satisfying $V_y\equiv c$ for some constant $c>0$.
Since $V_{yy}=0$, it follows from \eqref{cuspidentity} that
$V_t=qc^{1+\gamma}$ for $y>0$.
Taking $V(0,0)=0$, we obtain $V(y,t)=cy+qtc^{1+\gamma}$ and hence
\[
 U_t=|U_x|^\gamma U_{xx}=qc^{1+\gamma},\qquad
 \frac{|U_x|}{|x|^q}=c
\]
for $x\ne0$.
The idea is to replace $c$ by a slowly diverging function of $(y,t)$
so that both $U_t$ and $|U_x|/|x|^q$ become unbounded near the origin
while $U_t-|U_x|^\gamma U_{xx}$ tends to zero.

\subsection{Failure of the time Lipschitz and spatial endpoint estimates}

Let $L(r)=\log\log(1/r)$ for $r>0$ sufficiently small. Set
\begin{equation}\label{profile}
 V(y,t)=
 \begin{cases}
yL(\sqrt{y^2+t^2})+qtL(\sqrt{y^2+t^2})^{1+\gamma},
 & (y,t)\ne(0,0),\\
 0, & (y,t)=(0,0).
 \end{cases}
\end{equation}

The following lemma shows that Lipschitz continuity in time and, for $\gamma\geq0$, the spatial endpoint estimate for the gradient may fail even for a continuous right-hand side.

\begin{lem}\label{timeexample} 
Let $\gamma>-1$ and let $U$ be given by \eqref{cuspchange}
and \eqref{profile}.
Then $U$ is a viscosity solution of \eqref{forced} in a neighborhood
of the origin with a continuous right-hand side $f_0$ satisfying
$f_0(0,0)=0$.
Moreover, $U_x(0,0)=0$ and
\[
 \lim_{t\to0}\frac{U(0,t)-U(0,0)}{t}=+\infty,\qquad
 \lim_{x\to0}\frac{|U_x(x,0)-U_x(0,0)|}{|x|^q}=+\infty.
\]
\end{lem}

\begin{proof}
Set $r:=\sqrt{y^2+t^2}$.
We first note that $U$ is continuous. 
Indeed, continuity at the origin follows from \eqref{profile} and the fact that $rL(r)^p\to0$ as $r\to0$ for every $p>0$. Differentiating \eqref{profile} and using $q(1+\gamma)=1$, we obtain, for $r>0$, 
\[
 \begin{aligned}
 V_y&=L(r)+\frac{y}{r}L'(r)\big(y+tL(r)^\gamma\big),\\
 V_t&=qL(r)^{1+\gamma}+\frac{t}{r}L'(r)\big(y+tL(r)^\gamma\big).
 \end{aligned}
\]
Differentiating the first identity once more in $y$ gives
\[
 V_{yy}=2\partial_y L(r)+\gamma tL(r)^{\gamma-1}\big(\partial_y L(r)\big)^2
       +\big(y+tL(r)^\gamma\big)\partial_{yy}L(r).
\]
Since
\[
 r\big(|\partial_y L(r)|+|\partial_t L(r)|\big)+r^2|\partial_{yy}L(r)|
 \leq C\big(r|L'(r)|+r^2|L''(r)|\big)\leq\frac{C}{\log(1/r)},
\]
it follows from $y,|t|\leq r$ and $L(r)\geq1$ for small $r>0$ that
\begin{equation}\label{logerror}
 |V_y-L(r)|+|yV_{yy}|+|V_t-qL(r)^{1+\gamma}|
 \leq C\frac{1+L(r)^\gamma}{\log(1/r)}.
\end{equation}
Since $\log(1/r)=e^{L(r)}$, we have $V_y/L(r)\to1$ as $r\to0$.
Choose $r_0>0$ so small that
\begin{align} \label{vybound}
0<\tfrac12 L(r)\leq V_y\leq 2L(r)\qquad\text{for }0<r<r_0.    
\end{align}
For $0<r<r_0$, define
\[
 f_0(x,t):=V_t-V_y^\gamma\big(qV_y+(1+q)yV_{yy}\big).
\]
Since $U_t=V_t$, it follows from \eqref{cuspidentity} that
\begin{equation}\label{f0identity}
 f_0(x,t)=U_t-|U_x|^\gamma U_{xx}
\end{equation}
whenever $x\ne0$ and $r<r_0$.
By \eqref{logerror}, $V_t=qL(r)^{1+\gamma}+o(1)$ as $r\to0$.
For the second term in the definition of $f_0$, the bounds on $V_y$
and the mean value theorem give
\[
 V_y^\gamma\leq CL(r)^\gamma,\qquad
 |V_y^{1+\gamma}-L(r)^{1+\gamma}|
 \leq CL(r)^\gamma|V_y-L(r)|
\]
for all $\gamma>-1$. Hence, by \eqref{logerror},
\begin{align*}
 \big|V_y^\gamma\big(qV_y+(1+q)yV_{yy}\big)-qL(r)^{1+\gamma}\big|
 &\leq CL(r)^\gamma\big(|V_y-L(r)|+|yV_{yy}|\big)\\
 &\leq C\frac{L(r)^\gamma(1+L(r)^\gamma)}{\log(1/r)}
 \longrightarrow0\qquad\text{as }r\to0.
\end{align*}
Combining these estimates, we obtain
\[
 \begin{aligned}
 f_0(x,t)
 =\big(V_t-qL(r)^{1+\gamma}\big)-\big(V_y^\gamma(qV_y+(1+q)yV_{yy})-qL(r)^{1+\gamma}\big)
 \longrightarrow0
 \end{aligned}
\]
as $r\to0$.
Thus $f_0$ extends continuously to the origin by defining $f_0(0,0):=0$.
By \eqref{f0identity}, $U$ satisfies \eqref{forced} in the classical sense whenever $r<r_0$ and $x\ne0$.

It remains to show that $U$ satisfies \eqref{forced} in the viscosity sense at $x=0$.
Fix $0<|t_0|<r_0$. By \eqref{cuspchange} and the chain rule,
\[
 U_x(0,t_0)=V_y(0,t_0)y'(0)=0.
\]
Thus every test function $\varphi$ at $(0,t_0)$ satisfies
$\varphi_x(0,t_0)=0$, so condition \textup{(i)} of
Definition~\ref{viscosity} is vacuous.
To verify condition \textup{(ii)}, note that $V_y>0$ implies that $U(\cdot,t_0)$ has a strict minimum at $x=0$.
Hence no test function of the form $\psi(t)$ touches $U$ from above at $(0,t_0)$, so the subsolution inequality in \textup{(ii)} holds vacuously.
For the supersolution inequality, suppose that $\psi(t)$
touches $U$ from below at $(0,t_0)$.
By the definition of $f_0$ and $V_y(0,t_0)=L(|t_0|)$,
\[
\psi'(t_0)=U_t(0,t_0)=V_t(0,t_0) =f_0(0,t_0)+qL(|t_0|)^{1+\gamma}>f_0(0,t_0).
\]
We now verify the equation at the origin.
By \eqref{profile}, we have
\[
 \frac{U(0,t)-U(0,0)}{t}=qL(|t|)^{1+\gamma}
 \longrightarrow+\infty\qquad\text{as }t\to0.
\]
There is neither an upper nor a lower test function for $U$ at $(0,0)$.
Indeed, if $\varphi$ touches $U$ from above (resp., below) at $(0,0)$, then
\[
 \frac{U(0,t)-U(0,0)}{t}
 \leq\frac{\varphi(0,t)-\varphi(0,0)}{t}
\]
for sufficiently small $t>0$ (resp., $t<0$).
This is impossible since the left-hand side tends to $+\infty$, while the right-hand side tends to $\varphi_t(0,0)$ as $t\to0$.
Thus $U$ is a viscosity solution of \eqref{forced} with right-hand side $f_0$ in a neighborhood of the origin.

Finally, the first limit in the statement has already been established.
For the second, note that $U(x,0)=yL(y)=o(|x|)$ since $q>0$, so $U_x(0,0)=0$.
By \eqref{cuspidentity}, for $x\ne0$,
\[
 \frac{|U_x(x,0)|}{|x|^q}=V_y(y,0)
 =L(y)-\frac{1}{\log(1/y)}\longrightarrow+\infty
 \qquad\text{as }x\to0. \qedhere
\]
\end{proof}

\subsection{Failure of the temporal endpoint gradient estimate}

Throughout this subsection, we assume $\gamma>0$.
The function $U$ constructed in Lemma~\ref{timeexample} satisfies $U_x(0,t)=0$ for all $t$ and hence does not yield the failure of the temporal endpoint estimate at the origin.
To overcome this difficulty while preserving the spatial profile at $t=0$, we consider a time-dependent translation of $U$ that moves the minimum of $U(\cdot,t)$ from $0$ to $a(t)>0$ for $t\ne0$.
Before proving Lemma~\ref{movingsource}, we briefly explain the motivation for our construction.

Consider first the translation $u(x,t)=U(x-a(t),t)$, where $a$ is
continuous, $a(0)=0$, and $a$ is of class $C^1$ for $t\ne0$.
Since $u_x(0,0)=U_x(0,0)=0$, we have
\[
 \frac{|u_x(0,t)-u_x(0,0)|}{|t|^{1/(2+\gamma)}}
 =\frac{|U_x(-a(t),t)|}{|t|^{1/(2+\gamma)}}.
\]
By \eqref{vybound} and the fact that $L$ is decreasing,
\begin{equation}\label{vytimebound}
 V_y(y,t)\leq 2L(\sqrt{y^2+t^2})\leq 2L(|t|)
\end{equation}
for $(y,t)$ sufficiently close to the origin with $t\ne0$.
If $a'$ were bounded near $t=0$, then $a(t)=O(|t|)$
and hence, by \eqref{cuspidentity} and \eqref{vytimebound},
\[
 \frac{|U_x(-a(t),t)|}{|t|^{1/(2+\gamma)}}
 \leq C\frac{a(t)^q L(|t|)}{|t|^{1/(2+\gamma)}}
 \leq CL(|t|)|t|^{q-1/(2+\gamma)}
 \longrightarrow0
 \qquad\text{as }t\to0,
\]
since $q>1/(2+\gamma)$.
Thus, to violate the temporal endpoint estimate at the origin,
$a'$ must be unbounded near $t=0$.

However, the translation introduces the additional term $-a'(t)U_x(x-a(t),t)$ into the right-hand side of \eqref{forced}.
For each fixed small $x\ne0$, this term is unbounded near $t=0$, since $U_x(x-a(t),t)\to U_x(x,0)\ne0$ as $t\to0$.
We therefore restrict the translation to a neighborhood of the origin that shrinks as $t\to0$, where the smallness of $|U_x|$ can be used to control this term.

We now make this construction precise.

\begin{lem}\label{movingsource} 
Let $\gamma>0$ and let $U$ be as in Lemma~\ref{timeexample}.
There exists a viscosity solution $u$ of \eqref{forced} in a neighborhood
of the origin, with a continuous right-hand side $f$ satisfying
$f(0,0)=0$, such that $u(\cdot,0)=U(\cdot,0)$ and
\[
 \lim_{t\to0}\frac{|u_x(0,t)-u_x(0,0)|}{|t|^{1/(2+\gamma)}}=+\infty,
 \qquad
 \lim_{t\to0}\frac{u(0,t)-u(0,0)}{t}=+\infty.
\]
\end{lem}

\begin{proof}
\textit{Localized translation and error estimates.}
Choose a cutoff function $\chi\in C_c^\infty(-2,2)$ with
$0\leq\chi\leq1$ and $\chi=1$ on $[-1,1]$.
For sufficiently small $|t|>0$, define
\[
 z(x,t):=x-a(t)\chi(x/R(t)),\qquad u(x,t):=U(z(x,t),t),
\]
where $a=a(t)$ and $R=R(t)$ are positive functions of class $C^1$ for $t\ne0$,
to be chosen so that
\begin{equation}\label{motionhyp}
 R(t),\,\frac{a(t)}{R(t)}\longrightarrow0\quad\text{as }t\to0,
 \qquad |ta'(t)|\leq Ca(t),\quad |tR'(t)|\leq CR(t).
\end{equation}
Since $|z(x,t)-x|\leq a(t)\to0$ uniformly in $x$ as $t\to0$ and $U$ is continuous, we extend $u$ continuously to $t=0$ by setting $u(x,0):=U(x,0)$.
By the choice of $\chi$, we have $z=x$ for $|x|\geq2R$ and $z=x-a$ for $|x|\leq R$.
In particular, for sufficiently small $|t|>0$, \eqref{cuspidentity} and \eqref{vybound} give
\begin{equation}\label{movinggradient}
 u_x(0,t)=U_z(-a,t)
 =-a^q V_y\left(\frac{a^{1+q}}{1+q},t\right).
\end{equation}
Differentiating $z$ gives
\[
 z_x=1-\frac aR\chi'(x/R),\qquad
 z_{xx}=-\frac a{R^2}\chi''(x/R),\qquad
 z_t=-a'\chi(x/R)+a\frac{R'}R\frac xR\chi'(x/R).
\]
By \eqref{motionhyp} and the compact support of $\chi$,
\begin{equation}\label{motionder}
 |z_x-1|+R|z_{xx}|+\frac{|t|}{R}|z_t|\leq C\frac aR.
\end{equation}
Since $a/R\to0$ as $t\to0$, for sufficiently small $|t|>0$
we have $a<R$ and $1/2\leq z_x\leq2$.
For each such $t$, the identity $z=x-a$ for $|x|\leq R$
gives $z(a(t),t)=0$.
The strict monotonicity of $z(\cdot,t)$ then implies that
$z(x,t)=0$ if and only if $x=a(t)$.
Moreover, $V_y>0$ implies that $U(\cdot,t)$ has a strict minimum
at $0$, and hence $u(\cdot,t)$ has a strict minimum at $a(t)$.

For sufficiently small $|t|>0$ and $x\ne a(t)$,
define $f(x,t):=u_t-|u_x|^\gamma u_{xx}$.
By the chain rule,
\[
 u_x=U_z z_x,\qquad
 u_{xx}=U_{zz}z_x^2+U_z z_{xx},\qquad
 u_t=U_z z_t+U_t,
\]
where the derivatives of $U$ are evaluated at $(z,t)$.
Since $z_x>0$ and $z\ne0$, it follows from \eqref{f0identity} that
\[
 f(x,t)-f_0(z,t)
 =U_z z_t+(1-z_x^{2+\gamma})|U_z|^\gamma U_{zz}
 -z_x^\gamma z_{xx}|U_z|^\gamma U_z.
\]
For $|x|\geq2R$, the right-hand side vanishes.
For $|x|\leq2R$, we have $|z|\leq3R$.
Write $A:=L(|t|)$, $y:=|z|^{1+q}/(1+q)$, and
$r:=\sqrt{y^2+t^2}$.
Since $r\to0$ uniformly for $|z|\leq3R$ as $t\to0$,
\eqref{vytimebound} and \eqref{logerror} give
$0<V_y\leq2A$ and $|yV_{yy}|\leq1$ in this region.
By \eqref{cuspidentity},
\[
 |U_z|\leq CAR^q,\qquad
 |U_z|^\gamma|U_{zz}|\leq CA^{1+\gamma}\quad(z\ne0).
\]
Using \eqref{motionder}, $|1-z_x^{2+\gamma}|\leq C|1-z_x|$,
and $q(1+\gamma)=1$, we obtain
\begin{equation}\label{movingerror}
 \begin{aligned}
 |f(x,t)-f_0(z,t)|
 &\leq C\left(\frac{aAR^q}{|t|}+\frac aR A^{1+\gamma}
              +\frac a{R^2}(AR^q)^{1+\gamma}\right)\\
 &\leq C\left(\frac{aAR^q}{|t|}+\frac aR A^{1+\gamma}\right)
 \end{aligned}
\end{equation}
for $|x|\leq2R$ and $x\ne a(t)$.

\smallskip
\noindent\textit{Choice of $R$ and $a$.}
For fixed $a$ and $t$, the first term in the last line of
\eqref{movingerror} increases with $R$ and the second decreases. We balance the two by taking
$R^{1+q}=|t|A^\gamma$. We now choose $a$ so that
$(a/R)A^{1+\gamma}\to0$ while the temporal H\"older quotient of
$u_x$ diverges.

At $z=-a$ we have $y=a^{1+q}/(1+q)\leq R^{1+q}=|t|A^\gamma$.
Hence $|t|\leq r\leq C|t|A^\gamma$, so
\[
 \log(1/r)=\log(1/|t|)+O(\log A)=e^A(1+o(1)).
\]
Taking logarithms gives $L(r)=A+o(1)$ as $t\to0$. Thus
\eqref{logerror} and \eqref{movinggradient} yield
$|u_x(0,t)|=(1+o(1))Aa^q$. Since $q/(1+q)=1/(2+\gamma)$ and
$q(1+\gamma)=1$,
\[
 \frac{Aa^q}{|t|^{1/(2+\gamma)}}
 =A\left(\frac aR\right)^q A^{\gamma q/(1+q)}
 =\left(\frac aR A^{1+\gamma} A^{\gamma/(1+q)}\right)^q.
\]
It therefore suffices to let $(a/R)A^{1+\gamma}$ tend to zero more
slowly than $A^{-\gamma/(1+q)}$. Since $\gamma>0$, we may take
$(a/R)A^{1+\gamma}=1/\log A$. Our choices are thus
\begin{equation}\label{motion}
 R(t):=(|t|A^\gamma)^{1/(1+q)},\qquad
 a(t):=\frac{R(t)}{A^{1+\gamma}\log A}.
\end{equation}
Clearly $R\to0$ and $a/R\to0$. Since $tA'=-1/\log(1/|t|)$,
logarithmic differentiation of \eqref{motion} gives
\[
 \frac{tR'}R=\frac1{1+q}\left(1+\gamma\frac{tA'}A\right),\qquad
 \frac{ta'}a=\frac{tR'}R-(1+\gamma)\frac{tA'}A-\frac{tA'}{A\log A}.
\]
This verifies \eqref{motionhyp}. By \eqref{movingerror} and the choice
of $R$, for $t\ne0$ and $x\ne a(t)$ we have
\begin{equation}\label{tradeoff}
 |f(x,t)-f_0(z,t)|\leq C\frac{aAR^q}{|t|}
 =C\frac aR A^{1+\gamma}=\frac C{\log A}\longrightarrow0
 \qquad\text{as }t\to0.
\end{equation}
Since $u_x(0,0)=U_x(0,0)=0$, we also obtain
\[
 \frac{|u_x(0,t)-u_x(0,0)|}{|t|^{1/(2+\gamma)}}
 =(1+o(1))\left(\frac{A^{\gamma/(1+q)}}{\log A}\right)^q
 \longrightarrow+\infty\qquad\text{as }t\to0.
\]

\smallskip
\noindent\textit{Continuity of $f$ and verification of the viscosity inequalities.}
Fix $t_0\ne0$ sufficiently close to zero. Since $a(t_0)<R(t_0)$,
we have $z=x-a(t)$ in a neighborhood of $(a(t_0),t_0)$. Thus
\[
 f(x,t)=f_0(z,t)-a'(t)U_z(z,t)\qquad\text{for }x\ne a(t)
\]
in this neighborhood. As $(x,t)\to(a(t_0),t_0)$, we have
$a'(t)\to a'(t_0)$ and $U_z(z,t)\to U_z(0,t_0)=0$.
Hence $f$ extends continuously to the curve for $t\ne0$ by setting
$f(a(t),t):=f_0(0,t)$.

Set $f(x,0):=f_0(x,0)$. For $t\ne0$ and $|x|\geq2R(t)$, we have
$u=U$ and $f=f_0$. Since $R(t)\to0$, these identities hold in a
neighborhood of each $(x_0,0)$ with $x_0\ne0$.
To verify continuity at the origin, we use \eqref{tradeoff} to obtain
\[
 |f(x,t)-f_0(0,0)|\leq\frac C{\log A}+|f_0(z,t)-f_0(0,0)|
 \qquad (t\ne0).
\]
Since $|z|\leq|x|+a(t)$ and $f_0$ is continuous, we conclude that
$f(x,t)\to0=f(0,0)$ as $(x,t)\to(0,0)$.

It remains to verify \eqref{forced} in the viscosity sense along
$x=a(t)$, where we set $a(0)=0$.
For $t_0\ne0$, let $x_0=a(t_0)$. Then $u_x(x_0,t_0)=0$.
Differentiating $U(x_0-a(t),t)$ at $t=t_0$ with $x_0$ fixed, we obtain
\[
 \begin{aligned}
 u_t(x_0,t_0)
 &=U_t(0,t_0)-a'(t_0)U_z(0,t_0)\\
 &=f_0(0,t_0)+qL(|t_0|)^{1+\gamma}>f(x_0,t_0).
 \end{aligned}
\]
Since $u(\cdot,t_0)$ has a strict minimum at $x_0$, the viscosity
inequalities follow as in the proof of Lemma~\ref{timeexample}.

At the origin, the mean value theorem and the bound on $U_z$ give
\[
 \frac{|u(0,t)-U(0,t)|}{|t|}
 =\frac{|U(-a,t)-U(0,t)|}{|t|}
 \leq C\frac{aAR^q}{|t|}
 =C\frac aR A^{1+\gamma}\longrightarrow0.
\]
Since $u(0,0)=U(0,0)$, the second limit follows from
Lemma~\ref{timeexample}. As in the proof of that lemma, this limit
excludes both upper and lower tests at the origin.
Thus $u$ is a viscosity solution of \eqref{forced} with right-hand side $f$.
\end{proof}

We now return to the full range $\gamma>-1$ and extend the
one-dimensional examples constructed in Lemmas~\ref{timeexample}
and~\ref{movingsource} to higher dimensions.

\begin{proof}[Proof of Proposition~\ref{badsource}] 
Let $v$ and $g$ be the solution and right-hand side given by Lemma~\ref{timeexample}, using Lemma~\ref{movingsource} instead when $\gamma>0$.
Set $t_0:=-1/8$ and choose $\rho>0$ sufficiently small.
For $(x,t)\in Q_1$, define
\[
 u(x,t):=v\big(\rho x_1,\rho^{2+\gamma}(t-t_0)\big),\qquad
 f(x,t):=\rho^{2+\gamma}g\big(\rho x_1,\rho^{2+\gamma}(t-t_0)\big).
\]
By \eqref{scale}, $u$ is a bounded viscosity solution of \eqref{forced} with $F(X)=\tr X$ and $f\in C(Q_1)\cap L^\infty(Q_1)$.
Indeed, writing $x=(x_1,x')$, we restrict test functions $\varphi$ to fixed $x'$ and use that $D_{x'}\varphi=0$ and $\Delta_{x'}\varphi\geq0$ (resp., $\leq0$) at upper (resp., lower) contacts.

By construction, $u$ fails to be Lipschitz in time at $(0,t_0)\in Q_{1/2}$.
Since $u(he_1,t_0)=U(\rho h,0)$, the spatial quotient in the statement tends to $+\infty$ along the $x_1$-axis by Lemma~\ref{timeexample}.
If $\gamma>0$, the temporal quotient also tends to $+\infty$ by Lemma~\ref{movingsource}.
\end{proof}

\vspace{0.2cm}
\noindent{\bf Acknowledgments.} 
H. Kim was supported by the National Research Foundation of Korea grant funded by the Korean Government (NRF-2022R1A2C1009312).
S. Kim was supported by King Abdullah University of Science and Technology (KAUST) under Award No. ORFS-CRG12-2024-6430.

\vspace{0.2cm}
\noindent{\bf AI Disclosure.} 
During the preparation of this manuscript, the authors used ChatGPT (OpenAI, Astra 6 and Astra 6.2) to improve the writing and proofs, assist with reference searches, and help check the manuscript for errors and inconsistencies.
The authors take full responsibility for the content of the manuscript.

\vspace{0.2cm}
\noindent{\bf Data Availability.}
Data sharing does not apply to this article as no datasets were generated or analyzed during the current study.

\end{document}